\pdfoutput=1
\documentclass[11pt,a4paper]{article}

\usepackage[utf8]{inputenc}
\usepackage[T1]{fontenc}
\usepackage{lmodern}
\usepackage[margin=2.5cm]{geometry}
\usepackage{microtype}
\usepackage{amsmath,amssymb,amsthm}
\usepackage{enumitem}
\usepackage{graphicx}
\usepackage{xcolor}
\usepackage[round,authoryear,longnamesfirst]{natbib}
\usepackage{tikz}
\usetikzlibrary{positioning,arrows.meta,fit}
\usepackage{subcaption}
\usepackage{authblk}
\usepackage[colorlinks,allcolors=blue!50!black]{hyperref}
\usepackage{doi}
\usepackage{orcidlink}
\usepackage{algorithm}
\usepackage[noend]{algpseudocode}

\algnewcommand{\IfThen}[2]{\State \algorithmicif\ #1\ \algorithmicthen\ #2}
\algnewcommand{\ElsIfThen}[2]{\State \algorithmicelse\ \algorithmicif\ #1\ \algorithmicthen\ #2}
\algnewcommand{\ElseDo}[1]{\State \algorithmicelse\ #1}

\tikzset{
        vertex/.style={
        circle,
        draw=black,
        line width=.8pt,
        minimum size=2.5mm,
        inner sep=0pt
    },
        obs2/.style={
        vertex,
        fill=black
    },
        obs/.style={
        vertex,
        fill=brown!75
    },
        newobs/.style={
        vertex,
        fill=green!60!black
    },
        unobs/.style={
        vertex,
        fill=white
    },
        edge/.style={
        line width=.8pt
    },
        force/.style={
        -{Stealth[length=2.8mm]},
        blue,
        very thick
    }
}

\theoremstyle{plain}
\newtheorem{teo}{Theorem}[section]
\newtheorem{lema}[teo]{Lemma}
\newtheorem{prop}[teo]{Proposition}
\newtheorem{coro}[teo]{Corollary}
\theoremstyle{definition}
\newtheorem{obs}[teo]{Remark}
\newtheorem{defi}[teo]{Definition}
\newtheorem{ejem}[teo]{Example}

\allowdisplaybreaks

\hypersetup{
  pdftitle={Structural characterizations and algorithmic results for the fault-tolerant power dominating set problem},
  pdfauthor={José Digrazia, Mauro Lucci, Paola Tolomei}
}

\title{Structural characterizations and algorithmic results for the fault-tolerant power dominating set problem}

\author[1,2]{José Digrazia\thanks{Corresponding author. E-mail: \href{mailto:jose272@fceia.unr.edu.ar}{\texttt{jose272@fceia.unr.edu.ar}}}}
\author[1,2]{Mauro Lucci\,\orcidlink{0009-0009-7678-1716}\thanks{E-mail: \href{mailto:mlucci@fceia.unr.edu.ar}{\texttt{mlucci@fceia.unr.edu.ar}}}}
\author[1,2]{Paola Tolomei\,\orcidlink{0009-0002-9369-2220}\thanks{E-mail: \href{mailto:ptolomei@fceia.unr.edu.ar}{\texttt{ptolomei@fceia.unr.edu.ar}}}}
\affil[1]{Departamento de Matemática, Facultad de Ciencias Exactas, Ingeniería y Agrimensura, Universidad Nacional de Rosario, Av.\ Pellegrini 250, Rosario (2000), Santa Fe, Argentina}
\affil[2]{Consejo Nacional de Investigaciones Científicas y Técnicas (CONICET), Ocampo y Esmeralda S/N, Rosario (2000), Santa Fe, Argentina}
\date{}

\begin{document}

\maketitle

\begin{abstract}
The power dominating set problem (PDSP) models the placement of a minimum number of phasor measurement units (PMUs) to monitor an electric power network.
In this work we study its fault-tolerant version: for a non-negative integer $k$, the $k$-FPDSP asks for a minimum-cardinality $k$-fault-tolerant power dominating set, that is, a set of vertices that remains a power dominating set when any $k$ or fewer of its PMUs fail. Extending the characterization of power dominating sets through the neighborhoods of zero forcing forts, we prove that these sets are exactly those containing at least $k+1$ vertices of every fort neighborhood. From this we derive a characterization of feasible instances for $k \leq 3$.
We also show that, for every fixed $k$, the $k$-FPDSP is W[2]-hard parameterized by the solution size and its decision version is NP-complete even on split graphs, but the problem is solvable in polynomial time on graphs of bounded clique-width.
We then study the join operation: we give general bounds on the optimal value of a join and, for $k\in\{0,1\}$, determine it exactly in terms of a few parameters of the operands.
As an application, we present a linear-time algorithm based on the modular decomposition of $P_4$-sparse graphs that solves $k$-FPDSP for $k\in\{0,1\}$, in particular PDSP.
\end{abstract}

\medskip
\noindent\textbf{Keywords:} Power domination $\cdot$ Fault tolerance $\cdot$ $P_4$-sparse graphs $\cdot$ Fort neighborhoods

\section{Introduction}

Monitoring the state of an electric power network is a basic requirement for its safe and efficient operation.
Phasor measurement units (PMUs) allow this monitoring with high sampling rates, measuring voltages and currents in nearly real time. Since these devices are costly, it is natural to ask for the minimum number of them needed to monitor the whole network. Representing the network as a graph $G=(V,E)$, whose vertices correspond to electrical substations and whose edges correspond to transmission lines, this question leads to a well-studied combinatorial optimization problem known as the \emph{power dominating set problem (PDSP)} \citep{HHHH2002}.

Given a set $S\subseteq V$ of vertices where PMUs are installed, the monitored vertices are determined by two rules \citep{Brueni2005}. First, a PMU at a vertex $v$ monitors every vertex in its closed neighborhood $N[v]$ (domination rule). Second, Kirchhoff's laws make some indirect measurements possible: if a monitored vertex has exactly one unmonitored neighbor, that neighbor becomes monitored (propagation rule). This rule is applied iteratively until no further vertex can be monitored. The set $S$ is a \emph{power dominating set} (PDS) of $G$ if, in the end, every vertex of $G$ is monitored, and the PDSP consists in finding a PDS of minimum cardinality $\gamma_P(G)$. Formal definitions are given in Section~\ref{sec:prelim}.

The PDSP is closely related to the minimum dominating set problem and to the zero forcing problem \citep{Bozeman2019}, since solutions of these problems can be seen as PDSs in which only the domination rule or only the propagation rule is applied, respectively. Consequently, every graph $G$ satisfies $\gamma_P(G) \leq \min\{\gamma(G),\gamma_{ZF}(G)\}$, where $\gamma(G)$ denotes the \emph{domination number} of $G$ and $\gamma_{ZF}(G)$ its \emph{zero forcing number}.

We now review the main algorithmic and structural results on the PDSP. The PDSP was formally introduced by \citet{HHHH2002}, motivated by the PMU placement problem previously studied in electrical engineering \citep{BMBA1993}. These authors proved that its decision version is NP-complete, even when restricted to bipartite graphs and to chordal graphs. \citet{Brueni2005} simplified the original observation rules, which involved both vertices and edges, to the vertex-only formulation that we adopt in this work. NP-completeness was later extended to split graphs \citep{Liao2005} and to planar graphs and circle graphs \citep{Guo2008}. \citet{Guo2008} further showed that the problem is W[2]-hard when parameterized by the solution size and that it admits no better approximation than the dominating set problem; inapproximability results for variants with bounded propagation were studied by \citet{Aazami2010}.

In contrast, the PDSP can be solved in linear time on trees \citep{HHHH2002}, on graphs of bounded treewidth \citep{kneis2006parameterized,Guo2008}, on block graphs \citep{Xu2006}, on interval graphs \citep{Liao2005}, and on circular-arc graphs \citep{Liao2013}. Among structural results, it is known
that $\gamma_P(G)\leq n/3$ for every connected graph with $n\geq 3$ vertices \citep{Zhao2006}, and the exact value of $\gamma_P$ has been determined for many families, such as grids \citep{Dorfling2006}. An overview of these results can be found in \citet{Dorbec2020}.

In parallel, the PDSP has been tackled with combinatorial optimization techniques, including integer linear programming formulations \citep{Brimkov2019} and metaheuristics \citep{Jovanovic2020}. In particular, \citet{smith2022} proposed a set covering formulation whose constraints correspond to the neighborhoods of zero forcing forts, together with a constraint generation procedure to separate them. Building on this model, \citet{Blasius2024} improved the separation of fort constraints, which allowed them to solve instances with up to 82071 vertices to optimality.

In practice, PMUs may fail due to device malfunctions or communication outages, and a minimum PDS is particularly vulnerable: the loss of a single device may leave part of the network unmonitored. Reliable monitoring therefore calls for PMU placements that remain PDSs even if some of the installed PMUs fail.
In this context, given an integer $k\geq 0$, a \emph{$k$-fault-tolerant power dominating set} ($k$-FPDS) of $G$ is a PDS that still monitors the whole network when any $k$ or fewer of its PMUs fail.
The \emph{$k$-fault-tolerant power dominating set problem} ($k$-FPDSP) consists of finding a $k$-FPDS of minimum cardinality, whose size we denote by $\gamma_P^k(G)$, or determining that none exists.
Since a $0$-FPDS is simply a PDS, the $k$-FPDSP generalizes the PDSP, and $\gamma_P^0(G)=\gamma_P(G)$.
Fault tolerance has also been studied for the dominating set problem \citep{Molnar2015} and some of its variants, such as the \emph{connected dominating set} \citep{Buchanan2015} and \emph{locating-dominating set} \citep{Slater2002,Jean2023} problems.

The $k$-FPDSP was introduced by \citet{Pai2010}, who studied it on grids and proposed approximation algorithms for $k\leq 3$.
More recently, \citet{Girish2024} determined $\gamma_P^k$ for the generalized Petersen graphs $GP(m,1)$ and $GP(m,2)$ and for certain subclasses of generalized cylinders, and \citet{Girish2026} studied how fault tolerance behaves when a graph is transformed into its line graph $L(G)$, showing that the induced set in $L(G)$ of a $k$-FPDS of $G$ tolerates a number of failures that depends on the degrees of its vertices.

A closely related variant is \emph{PMU-defect-robust power domination}, introduced by \citet{Bjorkman2023} (see also \citet{Bjorkman2023robust}), in which more than one PMU may be placed at the same vertex. These authors give general bounds and compute the parameter for complete bipartite graphs and block graphs. The difference between the two models can be large: in the star graph $K_{1,n}$, every $1$-FPDS has at least $n$ vertices, whereas in the robust version it suffices to place two PMUs at the center. Finally, \citet{Bjorkman2026} considered random PMU failures and related the expected number of monitored vertices to the fault-tolerant and robust versions of the problem.

To the best of our knowledge, the computational complexity of the $k$-FPDSP with $k \geq 1$, the behavior of $\gamma_P^k$ under the join operation, and the existence of efficient algorithms for particular graph classes, such as $P_4$-sparse graphs, have not been addressed in the literature. The present work studies these aspects, and its organization is as follows.
In Section~\ref{sec:prelim} we fix the notation, present the formal definitions of PDS and $k$-FPDS, and establish some elementary properties. In Section~\ref{sec:primeros} we extend the fort-based characterization of PDSs to $k$-FPDSs, use it to study the feasibility of $k$-FPDSP instances, and settle the computational complexity of the problem. In Section~\ref{sec:join} we give general bounds for the join operation, analyze the addition of a universal vertex, and obtain formulas for $\gamma_P$ and $\gamma_P^1$ of arbitrary joins. Building on these formulas, in Section~\ref{sec:algoritmo} we present a linear-time algorithm to solve the $k$-FPDSP on $P_4$-sparse graphs for $k\in\{0,1\}$; the case $k=0$ yields, in particular, a linear-time algorithm for the classical PDSP on this class. Finally, in Section~\ref{sec:conclusiones} we summarize the results and discuss directions for future work.

\section{Definitions, notation and preliminaries}\label{sec:prelim}

We denote by $\mathbb{Z}_+$ the set of nonnegative integers, $\mathbb{N}=\mathbb{Z}_+\setminus\{0\}$ and, for $m\in\mathbb{N}$, $[m]=\{1,\dots,m\}$.
We use standard graph terminology; see, for instance, \citet{West2001}. All graphs considered are finite, simple, undirected and nonempty. When we say that two graphs are equal we mean that they are isomorphic.

Let $G=(V,E)$ be a graph. For each $v\in V$, we denote by $N_G(v)$ and $N_G[v]$ the open and closed neighborhoods of $v$ in $G$, respectively. For a subset $U\subseteq V$, we define $N_G[U]=\bigcup_{u\in U}N_G[u]$ and $N_G(U)=N_G[U]\setminus U$. Whenever the graph is clear from the context, we may omit the subscript $G$.

For $n\in\mathbb{N}$, we denote by $K_n$ the complete graph on $n$ vertices, by $K_{1,n}$ the star with $n$ leaves, and by $P_n$ the path on $n$ vertices.
A vertex $v$ is said to be \emph{pendant} if $|N(v)|=1$. In this case, we say that $v$ \emph{hangs} from its unique neighbor. Similarly, we say that a $K_3$ \emph{hangs} from a vertex $v$ if there exist two distinct neighbors $u_1,u_2$ of $v$ such that $N[u_1]=N[u_2]=\{v,u_1,u_2\}$.

For $U\subseteq V$, let $G[U]$ denote the subgraph of $G$ induced by $U$. We write $G-U=G[V\setminus U]$, also denoted by $G\setminus U$, and $G-v=G-\{v\}$ for $v\in V$. The complement of $G$ is denoted by $\overline{G}$, and $I(G)$, or simply $I$, denotes the set of isolated vertices of $G$.

Given two graphs $G_1$ and $G_2$ with disjoint vertex sets, we denote by $G_1\cup G_2$ their \textit{disjoint union}, and their \emph{join} $G_1\oplus G_2$ is the graph obtained from $G_1\cup G_2$ by adding all edges $v_1v_2$ with $v_1\in V(G_1)$ and $v_2\in V(G_2)$. Both operations are associative and commutative, and $\overline{G_1\oplus G_2}=\overline{G}_1\cup\overline{G}_2$.
In particular, $G\oplus K_1$ is the graph obtained by adding a universal vertex to $G$.
Given $S\subseteq V(G_1 \oplus G_2)$, we say that $S$ is \emph{mixed} if $S\cap V(G_1)\neq\emptyset$ and $S\cap V(G_2)\neq\emptyset$, and \emph{non-mixed} otherwise.

A graph is a \emph{cograph} if it contains no induced subgraph isomorphic to $P_4$. Equivalently, every cograph can be constructed from a collection of disjoint copies of $K_1$ by repeatedly applying disjoint union and join operations \citep{Corneil1981}. A graph is \emph{$P_4$-sparse} if every subset of five vertices induces at most one subgraph isomorphic to $P_4$. In particular, every cograph is $P_4$-sparse.

\medskip

We next introduce the formal definitions underlying the notion of a power dominating set.
Following \citet{Dorbec2020}, given $S\subseteq V$, we define the sequence \((P^{i}(S))_{i \in \mathbb{Z}_+}\) of \emph{sets of vertices monitored} by \(S\) at step \(i\) as follows:

(i) $P^{0}(S) = N[S]$ \quad \textit{(domination rule);}

(ii) for \(i \in \mathbb{N}\), $
    P^{i}(S) = \bigcup \left\{ N[v] \;:\; v \in P^{i-1}(S),\; |N(v)\setminus P^{i-1}(S)| \le 1 \right\}$ \quad \textit{(propagation rule).}

\begin{figure}
\centering

\begin{subfigure}[t]{0.24\textwidth}
\centering
\begin{tikzpicture}[scale=.95]

\node[unobs,label=above:$v_1$] (1) at (0,2) {};
\node[obs2,label=right:$v_2$] (2) at (0,1) {};
\node[unobs,label=left:$v_3$]  (3) at (-1,0) {};
\node[unobs,label=right:$v_4$] (4) at (0,0) {};
\node[unobs,label=right:$v_5$] (5) at (1,0) {};
\node[unobs,label=below:$v_6$] (6) at (0,-1) {};
\node[unobs,label=below:$v_7$] (7) at (1,-1) {};
\draw[edge](1)--(2);
\draw[edge](2)--(3);
\draw[edge](2)--(4);
\draw[edge](2)--(5);
\draw[edge](4)--(3);
\draw[edge](4)--(6);
\draw[edge](6)--(7);

\end{tikzpicture}
\caption{Graph $G$, $S=\{v_2\}$}
\end{subfigure}
\hfill
\begin{subfigure}[t]{0.24\textwidth}
\centering
\begin{tikzpicture}[scale=.95]

\node[obs,label=above:$v_1$] (1) at (0,2) {};
\node[obs2,label=right:$v_2$]   (2) at (0,1) {};
\node[obs,label=left:$v_3$]    (3) at (-1,0) {};
\node[obs,label=right:$v_4$]   (4) at (0,0) {};
\node[obs,label=right:$v_5$]   (5) at (1,0) {};
\node[unobs,label=below:$v_6$] (6) at (0,-1) {};
\node[unobs,label=below:$v_7$] (7) at (1,-1) {};
\draw[edge](1)--(2);
\draw[edge](2)--(3);
\draw[edge](2)--(4);
\draw[edge](2)--(5);
\draw[edge](4)--(3);
\draw[edge](4)--(6);
\draw[edge](6)--(7);

\draw[force] (2)--(1);
\draw[force] (2)--(3);
\draw[force] (2)--(4);
\draw[force] (2)--(5);

\end{tikzpicture}
\caption{$P^0(S)=\{v_i\}_{i=1}^5$}
\end{subfigure}
\hfill
\begin{subfigure}[t]{0.24\textwidth}
\centering
\begin{tikzpicture}[scale=.95]

\node[obs,label=above:$v_1$] (1) at (0,2) {};
\node[obs2,label=right:$v_2$]   (2) at (0,1) {};
\node[obs,label=left:$v_3$]    (3) at (-1,0) {};
\node[obs,label=right:$v_4$]   (4) at (0,0) {};
\node[obs,label=right:$v_5$]   (5) at (1,0) {};
\node[obs,label=below:$v_6$] (6) at (0,-1) {};
\node[unobs,label=below:$v_7$] (7) at (1,-1) {};

\draw[edge](1)--(2);
\draw[edge](2)--(3);
\draw[edge](2)--(4);
\draw[edge](2)--(5);
\draw[edge](4)--(3);
\draw[edge](4)--(6);
\draw[edge](6)--(7);

\draw[force] (4)--(6);

\end{tikzpicture}
\caption{$P^1(S)= P^0(S) \cup N[v_4]$}
\end{subfigure}
\hfill
\begin{subfigure}[t]{0.24\textwidth}
\centering
\begin{tikzpicture}[scale=.95]

\node[obs,label=above:$v_1$] (1) at (0,2) {};
\node[obs2,label=right:$v_2$]   (2) at (0,1) {};
\node[obs,label=left:$v_3$]    (3) at (-1,0) {};
\node[obs,label=right:$v_4$]   (4) at (0,0) {};
\node[obs,label=right:$v_5$]   (5) at (1,0) {};
\node[obs,label=below:$v_6$] (6) at (0,-1) {};
\node[obs,label=below:$v_7$] (7) at (1,-1) {};

\draw[edge](1)--(2);
\draw[edge](2)--(3);
\draw[edge](2)--(4);
\draw[edge](2)--(5);
\draw[edge](4)--(3);
\draw[edge](4)--(6);
\draw[edge](6)--(7);

\draw[force] (6)--(7);

\end{tikzpicture}
\caption{$P^2(S)= P^1(S) \cup N[v_6]$ $= V$}
\end{subfigure}

\caption{Monitoring process from a set $S$.}
\label{fig:PDS}
\end{figure}
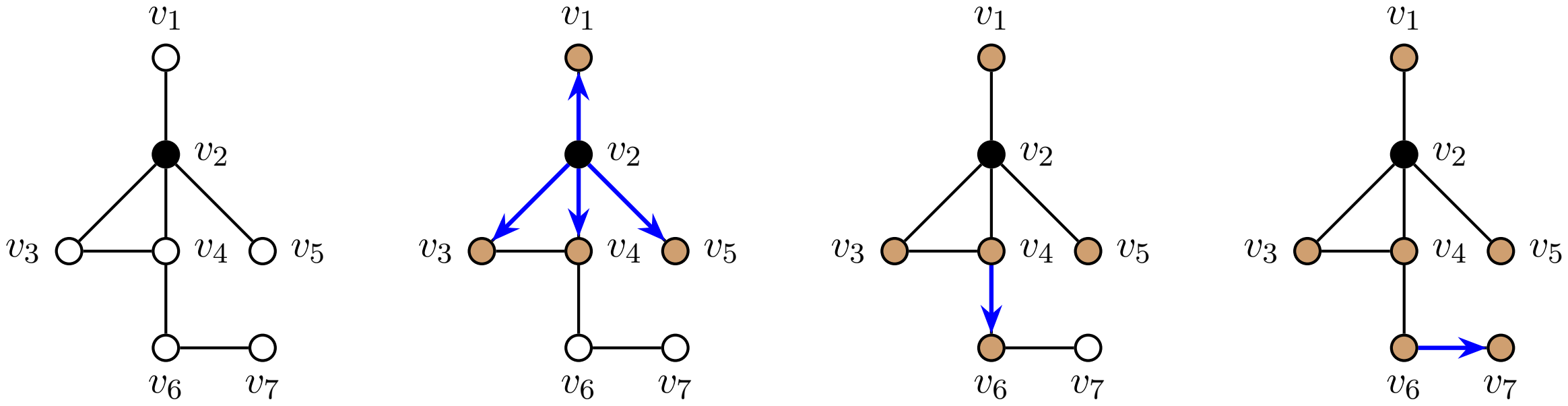

\noindent
If $P^{i}(S) = P^{i+1}(S)$ at some step, then the sequence reaches a fixed point, denoted by $P^{\infty}(S)$.
This fixed point is necessarily reached for some \(i < n\), where \(n = |V|\), so $P^{\infty}(S) = P^{n}(S)$.
Every set $S \subseteq V$ that monitors all vertices of $G$ using these rules, that is, such that $P^{\infty}(S) = V$, is called a \emph{power dominating set} (PDS).
Figure~\ref{fig:PDS} shows an example of this iterative process starting from a PDS consisting of a single vertex.

The \emph{power domination number} of a graph $G$, denoted by $\gamma_P(G)$, is the minimum cardinality of a PDS of $G$. A PDS of cardinality $\gamma_P(G)$ is called a \emph{minimum} PDS. Thus, the PDSP consists in finding a minimum PDS of a given graph $G$.

A nonempty set $F\subseteq V$ is a \emph{fort} of $G$ if every vertex $v \in N(F)$ satisfies $|N(v)\cap F|\geq 2$ \citep{Bozeman2019}.
In particular, a singleton $\{v\}$ is a fort if and only if $v$ is isolated, since every neighbor of $v$ has exactly one neighbor in $\{v\}$; hence, if $G$ has no isolated vertices, every fort of $G$ has at least two vertices.
\citet{smith2022} characterize PDSs as the sets of vertices that have nonempty intersection with the \emph{fort neighborhood} $N[F]$ of every fort $F$ of $G$.
We denote by $\mathcal{M}(G)$ the set of fort neighborhoods of $G$, whose cardinality may be exponential in $|V|$.

\begin{prop}[\citealp{smith2022}]\label{PDS}
Let $G=(V,E)$ be a graph and let $S \subseteq V$. Then $S$ is a PDS of $G$ if and only if $S\cap M\neq\emptyset$ for every $M\in\mathcal{M}(G)$.
\end{prop}

We now formalize the fault-tolerant version of a PDS.
\begin{defi}
Let $G = (V, E)$ be a graph.
Given $k \in \mathbb{Z}_+$, a set $S \subseteq V$ is a $k$-\emph{fault-tolerant power dominating set} ($k$-FPDS) of $G$ if, for every $U \subseteq S$ with $|U| \leq k$, $S \setminus U$ is a PDS of $G$.
The number $\gamma_P^k(G)$ is the minimum cardinality of a $k$-FPDS of $G$.
A $k$-FPDS of $G$ of minimum cardinality is called a \emph{minimum} $k$-FPDS.
\end{defi}

Therefore, the following optimization problem arises.

\smallskip

\noindent
\fbox{%
\begin{minipage}{0.8\linewidth}
\textbf{Fault-tolerant Power Dominating Set Problem (FPDSP)}\\
\textsc{instance}. A graph $G=(V,E)$ and $k \in \mathbb{Z}_+$.\\
\textsc{objective}. Find a minimum $k$-FPDS of $G$, or determine that none exists.
\end{minipage}%
}

\medskip

When $k$ is fixed and not part of the input, we denote the resulting problem by $k$-FPDSP.
Unlike the PDSP, where feasibility is guaranteed since $V$ is
trivially a PDS of $G$, an instance of the FPDSP may have no feasible solution. Accordingly, an instance of the FPDSP is a pair $(G,k)$, which is called \emph{feasible} if $G$ admits a $k$-FPDS, and \emph{infeasible} otherwise.
The following properties follow directly from the definition.

\begin{obs}\label{al-menos-k+1-vertices}\label{obs2}
Let $G=(V,E)$ be a graph and $k\in\mathbb{Z}_+$. Then:
\begin{enumerate}
    \item $\gamma_P^0(G) = \gamma_P(G)$;
    \item if $k\geq|V|$, then $(G,k)$ is infeasible;
    \item if $(G,k)$ is feasible, then $|V|\geq\gamma_P^k(G)\geq k+1$;
    \item if $(G,k)$ is infeasible, then $(G,l)$ is infeasible for every $l \geq k$; equivalently, if $(G,k)$ is feasible, then $(G,l)$ is feasible for every $l \leq k$;
    \item if $S \subseteq V$ is a $k$-FPDS of $G$, then every $S' \subseteq V$ with $S \subseteq S'$ is a $k$-FPDS of $G$.
\end{enumerate}
\end{obs}

By item~2, from now on we only consider instances $(G,k)$ with $k\leq|V|-1$. Even so, not every such instance is feasible: for example, for the graph in Figure~\ref{fig:PDS}, $(G,k)$ is feasible if and only if $k\leq 2$ (this will be justified later in Example~\ref{ej:figPDS}).

The following remark shows that the problem decomposes over disjoint unions of graphs, so that, whenever convenient, we may restrict the analysis to connected graphs.

\begin{obs}\label{fpds.componentes.conexas}
Let $m \in \mathbb{N}$ and $G = G_1 \cup \dots \cup G_m$ be the disjoint union of the graphs $G_1,\dots,G_m$.
Since the neighborhood in $G$ of each vertex of $G_i$ is contained in $V(G_i)$, both domination and propagation take place independently within each $G_i$.
Consequently, for every $S \subseteq V(G)$, $S$ is a $k$-FPDS of $G$ if and only if $S \cap V(G_i)$ is a $k$-FPDS of $G_i$ for every $i \in [m]$.
In particular, $(G,k)$ is feasible if and only if $(G_i,k)$ is feasible for every $i \in [m]$, and in that case $\gamma_P^k(G) = \sum_{i \in [m]} \gamma_P^k(G_i)$.
\end{obs}

The following result of \citet{Pai2010} states that $\gamma_P^k$ is strictly increasing in $k$ as long as the instance is feasible; we will use it repeatedly throughout the paper.

\begin{prop}[\citealp{Pai2010}]\label{pai.cota}
Let $G$ be a graph and $k\in\mathbb{Z}_+$ such that $(G,k+1)$ is feasible. Then $\gamma_P^k(G)<\gamma_P^{k+1}(G)$. In particular, $\gamma_P^k(G)\ge\gamma_P(G)+k$ for every $k \in \mathbb{Z}_+$ such that $(G,k)$ is feasible.
\end{prop}

\section{Structural properties and complexity of the FPDSP}
\label{sec:primeros}

In this section we characterize $k$-FPDSs and the feasibility of instances through fort neighborhoods, study the cases with $k\le 3$ explicitly, and analyze the computational complexity of the problem.
\subsection{Characterization through fort neighborhoods}

Our first result extends Proposition~\ref{PDS} to the fault-tolerant version. Recall that $\mathcal{M}(G)$ is the set of fort neighborhoods of $G$.

\begin{prop} \label{k-FPDS}
Let $G=(V,E)$ be a graph, $k \in \mathbb{Z}_+$ and $S \subseteq V$.
Then $S$ is a $k$-FPDS of $G$ if and only if $|S \cap M| \geq k+1$ for every $M \in \mathcal{M}(G)$.
\end{prop}
\begin{proof}
Suppose that $S$ is a $k$-FPDS and that there exists $M\in\mathcal M(G)$ with $|S\cap M|\le k$. Taking $U=S\cap M$, the set $S\setminus U$ is a PDS disjoint from $M$, which contradicts Proposition~\ref{PDS}. Conversely, if $|S\cap M|\ge k+1$ for every $M\in\mathcal M(G)$ and $U\subseteq S$ has at most $k$ vertices, then $|(S\setminus U)\cap M|\ge|S\cap M|-|U|\ge1$ for every $M$, and $S\setminus U$ is a PDS by Proposition~\ref{PDS}.
\end{proof}

Since every fort neighborhood is of the form $N[F]$ for some fort $F$ of $G$, the condition in Proposition~\ref{k-FPDS} can be stated equivalently as $|S\cap N[F]|\ge k+1$ for every fort $F$ of $G$. In the proofs below we use both forms as convenient.
In addition, we can also characterize feasibility through fort neighborhoods.

\begin{coro}\label{INFAC-FORT}
Let $G = (V,E)$ be a graph and $k \in \mathbb{Z}_+$. Then $(G,k)$ is an infeasible instance of the FPDSP if and only if there exists $M \in \mathcal{M}(G)$ such that $|M| \le k$.
Equivalently, $(G,k)$ is a feasible instance of the FPDSP if and only if $|M| \geq k +1$ for every $M \in \mathcal{M}(G)$.
\end{coro}

\begin{proof}
Since every superset of a $k$-FPDS is a $k$-FPDS, $(G,k)$ is feasible if and only if $V$ is a $k$-FPDS, which by Proposition~\ref{k-FPDS} is equivalent to $|M|=|V\cap M|\ge k+1$ for every $M\in\mathcal M(G)$.
\end{proof}

As a consequence of Proposition~\ref{k-FPDS}, if $(G,k)$ is
feasible and $G$ has $m$ pairwise disjoint fort neighborhoods,
then $\gamma_P^k(G)\ge m(k+1)$. The bound is tight, as witnessed by the disjoint union of $m$ copies of $K_n$, denoted by $mK_n$: $\gamma_P^k(mK_n)=m(k+1)$ for $n\ge 2$.

In the next section, we reformulate the condition in Corollary~\ref{INFAC-FORT} in terms of structural properties of $G$, without explicitly referring to fort neighborhoods, for small values of $k$.

\subsection{Feasibility for $k\leq 3$}

The instance $(G,0)$ of the FPDSP is always feasible: since $\gamma_P^0(G)=\gamma_P(G)$, this is the classical PDSP, where $V$ is trivially a PDS of $G$. In terms of Corollary~\ref{INFAC-FORT}, this corresponds to the fact that every fort neighborhood is nonempty. The following proposition shows that, for $k\in\{1,2\}$ and connected $G$, feasibility depends only on $|V(G)|$.

\begin{prop}\label{fpds-k1-factible}\label{fpds-k2-infactible}
Let $G=(V,E)$ be a connected graph and $k \in \{1,2\}$. The instance $(G,k)$ of the FPDSP is feasible if and only if $|V| \geq k+1$.
\end{prop}
\begin{proof}
Let $k\in\{1,2\}$ and suppose that $(G,k)$ is feasible. Since $N(V)=\emptyset$, the set $V$ is a fort of $G$, and its fort neighborhood is $N[V]=V$. Hence $V\in\mathcal{M}(G)$ and, by Corollary~\ref{INFAC-FORT}, $|V|\ge k+1$.
Conversely, suppose that $|V|\ge k+1$ and let $F$ be a fort of $G$. If $F=V$, then $|N[F]|=|V|\ge k+1$. Otherwise, since $G$ is connected, some vertex $v$ lies in $N(F)$. Because $F$ is a fort, $v$ has at least two neighbors in $F$. Hence $|N[F]|\ge 3\ge k+1$. By Corollary~\ref{INFAC-FORT}, $(G,k)$ is feasible.
\end{proof}

\begin{coro}\label{corolario2}
Let $G$ be a graph (not necessarily connected). The instance $(G,1)$ of the FPDSP is feasible if and only if $G$ has no isolated vertices, and the instance $(G,2)$ is feasible if and only if $G$ has neither isolated vertices nor connected components isomorphic to $K_2$.
\end{coro}
\begin{proof}
It follows from Proposition~\ref{fpds-k1-factible} and Remark~\ref{fpds.componentes.conexas}.
\end{proof}

The case $k=3$ no longer depends only on the number of vertices: as the next example shows, certain local structures produce fort neighborhoods with three vertices.

\begin{ejem}\label{ej:figPDS}
Let $G$ be the graph in Figure~\ref{fig:PDS}. The vertices $v_1$ and $v_5$ hang from $v_2$, so that $F=\{v_1,v_5\}$ is a fort of $G$ with $N[F]=\{v_1,v_2,v_5\}$. By Corollary~\ref{INFAC-FORT}, the instance $(G,k)$ is infeasible for every $k\geq 3$. On the other hand, since $G$ is connected and has seven vertices, by Proposition~\ref{fpds-k2-infactible} the instance $(G,k)$ is feasible for every $k\leq 2$.
\end{ejem}

\begin{prop}\label{fpds-k3-infactible}
Let $G=(V,E)$ be a connected graph. The instance $(G,3)$ of the FPDSP is feasible if and only if the following conditions hold:
\begin{enumerate}
    \item $|V| \geq 4$;
    \item at most one pendant vertex hangs from each vertex; and
    \item no $K_3$ hangs from any vertex.
\end{enumerate}
\end{prop}
\begin{proof}

Suppose first that the instance $(G,3)$ is feasible. By Remark~\ref{al-menos-k+1-vertices}, condition 1 holds. Let us check that conditions 2 and 3 hold as well.

Let $v\in V$ have two pendant vertices, that is, there exist $u,w\in V$ such that $u \neq w$ and $N(u)=N(w)=\{v\}$. Consider the fort $F=\{u,w\}$; then $N[F]=\{u,v,w\}$ and the instance is infeasible by Corollary~\ref{INFAC-FORT}. The same argument applies if a $K_3$ hangs from $v$: in this case there exist $u,w\in V$ such that $u \neq w$ and $N[u] = N[w] = \{v,u,w\}$, and by Corollary~\ref{INFAC-FORT} the instance is infeasible.

Conversely, suppose that conditions 1--3 hold and, for a contradiction, that the instance $(G,3)$ is infeasible. Then, by Corollary~\ref{INFAC-FORT}, there exists a fort $F$ such that $|N[F]|\le3$. Since $G$ is connected and $|V| \geq 4$, $G$ has no isolated vertices and thus $|F|\ge2$. Now, since $F\subseteq N[F]$ and $|N[F]|\le3$, there are two possibilities for $|F|$.

\emph{Case $|F|=3$.} In this case, $F=N[F]$, that is, $F$ has no neighbors outside $F$, which contradicts the connectivity and the order of $G$.

\emph{Case $|F|=2$.} Let $F=\{u_1,u_2\}$; then every vertex of $N(F)$ must have at least two neighbors in $F$. Since $|N[F]|\le3$, $F$ has exactly one neighbor. Let $v\in N(F)$. Then $vu_1$ and $vu_2$ are edges of $G$. If $u_1u_2\in E(G)$, this contradicts condition 3. If $u_1u_2\notin E(G)$, it contradicts condition 2.
\end{proof}

For $k\geq 4$, the variety of local structures that may give rise to small fort neighborhoods grows considerably, and we leave the search for an analogous characterization as future work.

\subsection{NP-completeness of the \texorpdfstring{$k$}{k}-FPDSP}

The decision version of the PDSP is NP-complete even when restricted to split graphs~\citep{Liao2005}.
Since the PDSP corresponds to the FPDSP with $k=0$, the FPDSP is NP-hard when $k$ is part of the input.
For a fixed $k\ge 1$, the decision version of the $k$-FPDSP asks, given a graph $G$ and an integer $t\ge 0$, whether $G$ has a $k$-FPDS of size at most $t$.
In this section we prove that this problem remains NP-complete even when restricted to split graphs.

The proposed reduction is based on the following lemma, which describes the effect of adding a universal vertex to a graph without isolated vertices.

\begin{lema}\label{lema:universal:sin:aislados}
Let $k\in\mathbb{N}$ and $H$ be a graph without isolated vertices such that $(H,k-1)$ is feasible. Then $\gamma_P^k(H\oplus K_1)=\gamma_P^{k-1}(H)+1$.
\end{lema}
\begin{proof}
Let $G=H\oplus K_1$ and let $u$ be the vertex of $K_1$.
Since $|V(H)| \geq 1$, $u$ is a universal vertex and therefore $G$ has no isolated vertices.
We first describe the forts of $G$. Since neither $H$ nor $G$ has isolated vertices, all their forts have at least two vertices. Let $F$ be a fort of $G$.

\emph{Case $u\in F$.} Since $u$ is universal, $N_G[F]=V(G)$.

\emph{Case $u\notin F$.} Then $F\subseteq V(H)$. Every $v\in N_H(F)$ belongs to $N_G(F)$ and satisfies $N_G(v)\cap F=N_H(v)\cap F$, so that $F$ is a fort of $H$; moreover, $N_G[F]=N_H[F]\cup\{u\}$.

Conversely, every fort $F$ of $H$ is a fort of $G$: the vertices of $N_G(F)$ are those of $N_H(F)$, which keep their neighbors in $F$, and $u$, which is adjacent to the $|F|\geq 2$ vertices of $F$.

Let $S$ be a minimum $(k-1)$-FPDS of $H$ and let $S'=S\cup\{u\}$. By Remark~\ref{al-menos-k+1-vertices}, $|S|\geq k$. If $F$ is a fort of $G$ with $u\in F$, then $|S'\cap N_G[F]|=|S'|\geq k+1$. If $u\notin F$, then $F$ is a fort of $H$ and, by Proposition~\ref{k-FPDS}, $|S'\cap N_G[F]|=|S\cap N_H[F]|+1\geq k+1$. Hence, by Proposition~\ref{k-FPDS}, $S'$ is a $k$-FPDS of $G$; in particular, $(G,k)$ is feasible and $\gamma_P^k(G)\leq |S| + 1 = \gamma_P^{k-1}(H)+1$.

Conversely, let $S$ be a minimum $k$-FPDS of $G$. Since $u$ belongs to every fort neighborhood of $G$, replacing a vertex of $S$ by $u$ does not decrease $|S\cap M|$ for any $M\in\mathcal{M}(G)$; then, we may assume that $u\in S$. Every fort $F$ of $H$ is a fort of $G$ and, by Proposition~\ref{k-FPDS},
$$|(S\setminus\{u\})\cap N_H[F]|=|S\cap N_G[F]|-1\geq k.$$
Again by Proposition~\ref{k-FPDS}, $S\setminus\{u\}\subseteq V(H)$ is a $(k-1)$-FPDS of $H$, and thus $\gamma_P^{k-1}(H)\leq |S|-1=\gamma_P^k(G)-1$.
\end{proof}

Applying the lemma $k$ times we obtain the following corollary, where we use the convention $H\oplus K_0=H$.

\begin{coro}\label{coro:universal:iterado}
Let $H$ be a graph without isolated vertices and $k\in\mathbb{Z}_+$. Then $\gamma_P^k(H\oplus K_k)=\gamma_P(H)+k$.
\end{coro}
\begin{proof}
We prove by induction on $j\in\{0,\dots,k\}$ that $(H\oplus K_j,j)$ is feasible and $\gamma_P^j(H\oplus K_j)=\gamma_P(H)+j$. For $j=0$ this is immediate, since $(H,0)$ is always feasible. Suppose it holds for some $j<k$. The graph $H\oplus K_j$ has no isolated vertices (it is $H$ if $j=0$, and has universal vertices if $j\geq 1$), and $(H\oplus K_j,j)$ is feasible by the induction hypothesis. Hence Lemma~\ref{lema:universal:sin:aislados} applies to $H\oplus K_j$ with $j+1$ in place of $k$ and, since $H\oplus K_{j+1}=(H\oplus K_j)\oplus K_1$, $(H\oplus K_{j+1},j+1)$ is feasible and $\gamma_P^{j+1}(H\oplus K_{j+1})=\gamma_P^j(H\oplus K_j)+1=\gamma_P(H)+j+1$.
\end{proof}

Corollary~\ref{coro:universal:iterado} yields a polynomial reduction from the PDSP to the $k$-FPDSP for every fixed $k$, which leads to the main result of this section.

\begin{teo}\label{teo:NP}
For every $k\in\mathbb{Z}_+$, the decision version of the $k$-FPDSP is NP-complete.
\end{teo}
\begin{proof}
Recall that an instance of the decision version of the $k$-FPDSP is a pair $(G,t)$, with $G$ a graph and $t\in\mathbb{Z}_+$, and the question is whether $\gamma_P^k(G)\leq t$, that is, whether $G$ admits a $k$-FPDS of size at most $t$.

The problem belongs to NP: a certificate is a set $S\subseteq V(G)$ with $|S|\leq t$, and to check that $S$ is a $k$-FPDS it suffices to compute $P^{\infty}(S\setminus U)$ for each of the $O(|S|^k)$ subsets $U\subseteq S$ with $|U|\leq k$, which takes polynomial time since $k$ is fixed.

For $k=0$, the $0$-FPDSP coincides with the PDSP, which is NP-hard \citep{HHHH2002}. So let $k\geq 1$. For NP-hardness, we reduce from the decision version of the PDSP.
We may assume that in the instance $(H,t)$ of PDSP the graph $H$ has no isolated vertices: every PDS contains all the isolated vertices of $H$, so by Remark~\ref{fpds.componentes.conexas}, removing the set $I$ of isolated vertices of $H$ and replacing $t$ by $t-|I|$ yields an equivalent instance, except when $H-I$ is empty or $t<|I|$, in which cases the answer is trivial.

We then construct $G=H\oplus K_k$ in polynomial time. By Corollary~\ref{coro:universal:iterado}, $\gamma_P^k(G)=\gamma_P(H)+k$, and therefore $\gamma_P(H)\leq t$ if and only if $\gamma_P^k(G)\leq t+k$.
\end{proof}

The reduction in Theorem~\ref{teo:NP} also transfers further hardness results of the PDSP to the $k$-FPDSP.

\begin{coro}\label{coro:NP:clases}
For every $k\in\mathbb{Z}_+$:
\begin{enumerate}
    \item the decision version of the $k$-FPDSP is NP-complete even when restricted to split graphs;
    \item the $k$-FPDSP is W[2]-hard parameterized by the solution size.
\end{enumerate}
\end{coro}
\begin{proof}
For $k=0$, both statements are the corresponding results for the PDSP cited below. So let $k\geq 1$.

1. The decision version of the PDSP is NP-complete on split graphs \citep{Liao2005}. This class is closed under induced subgraphs and under the addition of universal vertices. Therefore, if $H$ is split, so are $H-I$ and $(H-I)\oplus K_k$, and the reduction of Theorem~\ref{teo:NP} restricts to split graphs.

2. The PDSP is W[2]-hard parameterized by the solution size \citep{Guo2008}. The reduction of Theorem~\ref{teo:NP} is computable in polynomial time: removing the isolated vertices transforms the parameter $t$ into $t-|I|\leq t$, and the construction of $G$ transforms it into $t-|I|+k\leq t+k$. Since $k$ is a constant, the new parameter is bounded by a function of the original one, and therefore this is a parameterized reduction.
\end{proof}

\subsection{Polynomiality for bounded clique-width}
\label{subsec:cliquewidth}

We now show that, for every $k \in \mathbb{Z}_+$, the $k$-FPDSP can be solved in polynomial time on every class of graphs of bounded clique-width. To this end, we show that the characterization in Proposition~\ref{k-FPDS} is expressible in MSO$_1$, which allows us to apply the meta-theorem of \citet{Courcelle2000}.

Recall that the \emph{clique-width} of a graph is the minimum number of labels needed to construct it by means of the operations of creating a vertex with a label, disjoint union, adding all edges between the vertices of two given labels, and relabeling, and that a class of graphs has bounded clique-width if there is a constant bounding the clique-width of all its graphs \citep{CourcelleOlariu2000}.

We represent a graph $G=(V,E)$ as the structure $\langle V,E\rangle$ over the vocabulary $\tau_1=\{E\}$, where $E(x,y)$ indicates that $x$ and $y$ are adjacent. $\mathrm{LinEMSOL}(\tau_1)$ problems \citep{Courcelle2000} consist in optimizing a linear function of the cardinalities of vertex sets defined by an $\mathrm{MSOL}(\tau_1)$ formula. In particular, every problem of the form $\min\{|S| : G\models\varphi(S)\}$, with $\varphi$ an $\mathrm{MSOL}(\tau_1)$ formula, is such a problem.

By Proposition~\ref{k-FPDS}, a set $S\subseteq V$ is a $k$-FPDS if and only if $|S\cap N[F]|\geq k+1$ for every fort $F$ of $G$. To express this condition in $\mathrm{MSOL}(\tau_1)$, we write $F(x)$ for $x\in F$ and define the closed neighborhood of $F$ by
$$
N_F(x) := F(x)\vee \exists y\,\big(F(y)\wedge E(x,y)\big).
$$
The property of being a fort is expressed as
$$
\begin{aligned}
\mathrm{isFort}(F) := {}&\exists x\, F(x)\wedge \forall v\,\Big(\big(\neg F(v)\wedge N_F(v)\big)\rightarrow\\
&\exists u_1\exists u_2\,\big(u_1\neq u_2\wedge F(u_1)\wedge F(u_2)\wedge E(u_1,v)\wedge E(u_2,v)\big)\Big).
\end{aligned}
$$
Since $k$ is fixed, the condition $|S\cap N[F]|\geq k+1$ is expressed with $k+1$ first-order quantifiers:
$$
\mathrm{Cov}_k(S,F) := \exists x_1\cdots\exists x_{k+1}\Big(\bigwedge_{1\leq i<j\leq k+1} x_i\neq x_j\;\wedge\;\bigwedge_{i=1}^{k+1}\big(S(x_i)\wedge N_F(x_i)\big)\Big).
$$
Therefore, if we define
$$
\varphi_k(S) := \forall F\,\big(\mathrm{isFort}(F)\rightarrow\mathrm{Cov}_k(S,F)\big),
$$
then $S$ is a $k$-FPDS if and only if $G\models\varphi_k(S)$, and the $k$-FPDSP consists in finding $\min\{|S| : G\models\varphi_k(S)\}$, which is a $\mathrm{LinEMSOL}(\tau_1)$ problem. By the theorem of \citet{Courcelle2000}, we obtain the following result.

\begin{prop}\label{prop:linemsol}
    For every $k\in\mathbb Z_+$, the $k$-FPDSP is a $\mathrm{LinEMSOL}(\tau_1)$ problem. Consequently, it can be solved in linear time on every class of graphs of bounded clique-width, provided that a bounded-width expression of the graph is given.
\end{prop}

For $k=0$, the formula $\varphi_0$ expresses exactly the characterization of PDSs in Proposition~\ref{PDS}. \citet{kneis2006parameterized} gave a different MSOL$_1$ expression, which describes the set of monitored vertices as the least fixed point of the observation rules; the formulation through forts, instead, extends directly to $k\geq 1$.

As an application, cographs and $P_4$-sparse graphs have bounded clique-width, and in both classes an expression constructing the graph can be obtained in linear time \citep{Courcelle2000}.
Therefore, Proposition~\ref{prop:linemsol} implies that, for every fixed $k$, the $k$-FPDSP can be solved in linear time on both classes.

Nevertheless, Proposition~\ref{prop:linemsol} has two limitations. First, the length of $\varphi_k$ grows with $k$, so it does not directly extend to the case in which $k$ is part of the input, that is, to the FPDSP. Second, the constants hidden in the running time are huge, so the resulting algorithm is not practical.

For cographs and $P_4$-sparse graphs, we give a specific combinatorial algorithm for $k\leq 1$. Since these classes are built by disjoint unions and joins, and the former are handled by Remark~\ref{fpds.componentes.conexas}, it suffices to analyze the behavior of $\gamma_P^k$ under the join operation, which is what we study in the next section.

\section{The FPDSP under the join operation}\label{sec:join}

In this section we study the FPDSP on graphs of the form $G_1\oplus G_2$. We first describe the forts of the join and give general bounds (Subsection~\ref{subsectionestructura}). We then introduce the reduced graph $\widehat G$, which allows us to handle operands with isolated vertices, and use it to characterize the PDSs of a join. Finally, we analyze the addition of a universal vertex and obtain exact formulas for $k\in\{0,1\}$ for arbitrary joins.

The graph $G_1\oplus G_2$ is always connected, regardless of whether its operands are. Moreover, the feasibility of the instance $(G_1\oplus G_2,k)$ of the FPDSP does not necessarily imply the feasibility of $(G_1,k)$ or of $(G_2,k)$. Therefore, throughout this section we make no assumption on the connectivity or the feasibility of the operands of the join, unless explicitly stated otherwise.

Since most results in this section distinguish whether a set of vertices has vertices in both operands or not, we use the notions of mixed and non-mixed sets defined in Section~\ref{sec:prelim}, which we apply in particular to the forts of $G_1\oplus G_2$.

\subsection{First structural results and bounds}\label{subsectionestructura}

Since $k$-FPDSs are characterized through fort neighborhoods (Proposition~\ref{k-FPDS}), we begin by describing the forts of a join.
Note that if $F$ is a mixed fort of $G = G_1 \oplus G_2$, then $F\cap V(G_i)\neq\emptyset$ for $i\in\{1,2\}$, and $N_{G}[F] = V(G)$. In the non-mixed case, if $F\subseteq V(G_1)$ then $N_G[F]=N_{G_1}[F]\cup V(G_2)$. Similarly, if $F\subseteq V(G_2)$ then $N_G[F]=N_{G_2}[F]\cup V(G_1)$.

\begin{lema}\label{fuerte:de:un:lado}
Let $G=G_1\oplus G_2$ and let $F\subseteq V(G)$ be nonempty, with $F_i=F\cap V(G_i)$.
\begin{enumerate}
    \item  If $F$ is non-mixed, say $F\subseteq V(G_i)$, then $F$ is a fort of $G$ if and only if $F$ is a fort of $G_i$ and $|F|\ge2$.
    \item If $F$ is mixed, then $F$ is a fort of $G$ if and only if both of the following hold:
    \begin{enumerate}
        \item $N_{G_1}[F_1] = V(G_1)$ or $|F_2|\ge 2$;
        \item $N_{G_2}[F_2] = V(G_2)$ or $|F_1|\ge 2$.
    \end{enumerate}
\end{enumerate}
\end{lema}
\begin{proof}
    1. Without loss of generality, we prove the case $i = 1$.
Let $F$ be a fort of $G = G_1 \oplus G_2$. Since $G$ has no isolated vertices, $|F|\ge2$.
Moreover, $F$ is a fort of $G_1$.
Indeed, every vertex $v \in N_{G_1}(F)$ also belongs to $N_{G}(F)$ and, hence, must have at least two neighbors in $F$.

Suppose now that $F$ is a fort of $G_1$ such that $|F| \geq 2$. To prove that $F$ is a fort of $G$, let $v \in N_G(F)$.
If $v \in V(G_1)$, it follows from our assumption that $|N_{G_1}(v) \cap F| \geq 2$.
But, since $N_{G_1}(v) \subseteq N_{G}(v)$, we get $|N_{G}(v) \cap F| \geq 2$.
Otherwise, if $v \in V(G_2)$, then $v$ is adjacent to all the vertices of $F$ and, therefore, $|N_{G}(v) \cap F| = |F| \geq 2$.

2. Since $F$ is mixed, $N_G(F)=V(G)\setminus F$, so $F$ is a fort of $G$ if and only if every $v\in V(G)\setminus F$ has at least two neighbors in $F$. We prove that every $v\in V(G_1)\setminus F_1$ has at least two neighbors in $F$ if and only if $|F_2|\ge 2$ or $F_1$ is a dominating set of $G_1$, that is  $N_{G_1}[F_1] = V(G_1)$; the case of $V(G_2)\setminus F_2$ is analogous, exchanging the roles of $G_1$ and $G_2$. For $v\in V(G_1)\setminus F_1$ we have
\begin{equation}\label{eq:vecinos-mixto}
|N_G(v)\cap F| = |N_{G_1}(v)\cap F_1| + |F_2|,
\end{equation}
where $|F_2|\ge 1$ because $F$ is mixed.

Suppose that every $v\in V(G_1)\setminus F_1$ has at least two neighbors in $F$ and that $|F_2|<2$, that is, $|F_2|=1$. Then, by \eqref{eq:vecinos-mixto}, every $v\in V(G_1)\setminus F_1$ has some neighbor in $F_1$. Therefore, $F_1$ is a dominating set of $G_1$.

Conversely, let $v\in V(G_1)\setminus F_1$. If $|F_2|\ge 2$, then $|N_G(v)\cap F|\ge 2$ by \eqref{eq:vecinos-mixto}. Otherwise, $|F_2|=1$ and $F_1$ is a dominating set of $G_1$, so $v$ has a neighbor in $F_1$ and, again by \eqref{eq:vecinos-mixto}, $|N_G(v)\cap F|\ge 2$.
\end{proof}

Observe that the condition $|F|\ge2$ in item~1 is necessary: if $v$ is an isolated vertex of $G_i$, then $\{v\}$ is a fort of $G_i$ but not of $G_1\oplus G_2$.

By Proposition~\ref{k-FPDS}, and since every mixed fort has neighborhood $V(G_1\oplus G_2)$, mixed forts only impose $|S|\ge k+1$, which already follows from the non-mixed forts. Hence it suffices to check the non-mixed forts.

\begin{prop} \label{k-FPDS.join}
Let $G_1$ and $G_2$ be graphs such that $|V(G_i)| \geq 2$ for some $i \in \{1,2\}$, $G=G_1 \oplus G_2$, $k \in \mathbb{Z}_+$ and $S \subseteq V(G)$.
Then $S$ is a $k$-FPDS of $G$ if and only if $|S \cap N_G[F]| \geq k+1$ for every non-mixed fort $F$ of $G$.
\end{prop}
\begin{proof}
If $S$ is a $k$-FPDS of $G$, by the characterization in Proposition~\ref{k-FPDS} we have $|S \cap N_G[F]| \geq k+1$ for every fort $F$ of $G$, and in particular for every non-mixed fort $F$ of $G$.

Conversely, suppose that $|S \cap N_G[F]| \geq k+1$ for every non-mixed fort $F$ of $G$ and, without loss of generality, that $|V(G_1)| \geq 2$. Note that, considering $F'=V(G_1)$, a non-mixed fort of $G$, the hypothesis gives $|S|=|S \cap N_G[F']| \geq k+1$.

Again by hypothesis, and by Proposition~\ref{k-FPDS}, it suffices to prove that $|S \cap N_G[F]| \geq k+1$ for every mixed fort $F$ of $G$.
Let $F$ be a mixed fort of $G$; then $N_G[F]=V(G_1)\cup V(G_2)$ and $|S\cap N_G[F]|=|S|\ge k+1$, so $S$ is a $k$-FPDS of $G$.
\end{proof}

We now analyze the feasibility of the instance $(G_1 \oplus G_2, k)$ of the FPDSP. We prove that, if both $G_1$ and $G_2$ have sufficiently many vertices in terms of $k$, then $(G_1 \oplus G_2, k)$ is always feasible, regardless of the structure of both graphs. Moreover, we establish lower and upper bounds for $\gamma_P^k(G_1 \oplus G_2)$, also in terms of $k$.

\begin{prop}\label{gamma:k:join:entre:k+1:y:2k+2}
Let $k \in \mathbb{Z}_+$ and let $G_1$, $G_2$ be graphs with at least $k+1$ vertices each.
Then,
$$k+1 \leq \gamma_P^k(G_1 \oplus G_2) \leq 2(k+1).$$
\end{prop}
\begin{proof}
Let $S=S_1 \cup S_2$, where $S_i$ is an arbitrary subset of $V(G_i)$ with $|S_i|=k+1$, for $i\in\{1,2\}$. Let $F$ be a fort of $G_1\oplus G_2$. If $F\subseteq V(G_1)$, then $V(G_2)\subseteq N_G[F]$; if $F\subseteq V(G_2)$, then $V(G_1)\subseteq N_G[F]$; and if $F$ is mixed, then $N_G[F]=V(G_1\oplus G_2)$. In every case, $N_G[F]$ contains $S_1$ or $S_2$, so $|S\cap N_G[F]|\ge k+1$. By Proposition~\ref{k-FPDS}, $S$ is a $k$-FPDS of $G_1\oplus G_2$, and $\gamma_P^k(G_1 \oplus G_2) \leq |S|=2(k+1)$. Moreover, since $(G_1 \oplus G_2,k)$ is a feasible instance of the FPDSP, by Remark~\ref{al-menos-k+1-vertices} we have $k+1 \leq \gamma_P^k(G_1 \oplus G_2)$.
\end{proof}

We now bound the $k$-power domination number of the join in terms of those of its operands.

\begin{prop}\label{conjeduda}
Let $k_1,k_2 \in \mathbb{Z}_+$ and let $G_1$, $G_2$ be graphs, at least one of them with at least two vertices, such that $(G_1,k_1)$ and $(G_2,k_2)$ are feasible. Then,
$$\gamma_P^{k_1+k_2+1}(G_1 \oplus G_2) \leq \gamma_P^{k_1}(G_1) + \gamma_P^{k_2}(G_2).$$
\end{prop}
\begin{proof}
Since the instances are feasible, for each $i\in\{1,2\}$ we have $|V(G_i)|\geq k_i+1$ by Remark~\ref{obs2}, and $|N_{G_i}[F']| \geq k_i+1$ for every fort $F'$ of $G_i$ by Corollary~\ref{INFAC-FORT}.

Let $F$ be a fort of $G=G_1\oplus G_2$. If $F\subseteq V(G_1)$, then $F$ is a fort of $G_1$ by Lemma~\ref{fuerte:de:un:lado}, and hence
$$|N_G[F]|=|N_{G_1}[F]|+|V(G_2)|\geq k_1 +k_2 +2.$$
The case $F\subseteq V(G_2)$ is analogous. If $F$ is mixed, then
$$|N_G[F]| = |V(G_1)|+|V(G_2)|\geq k_1 + k_2 + 2.$$
Therefore, by Corollary~\ref{INFAC-FORT}, $(G,k_1+k_2+1)$ is feasible.

To prove the inequality, consider $S=S_1\cup S_2$, where $S_i\subseteq V(G_i)$ is a $k_i$-FPDS of $G_i$ for $i\in\{1,2\}$. By Proposition~\ref{k-FPDS.join}, it suffices to prove that $|S\cap N_G[F]|\ge k_1+k_2+2$ for every non-mixed fort $F$ of $G$. Let $F\subseteq V(G_1)$; the case $F\subseteq V(G_2)$ is analogous. By Lemma~\ref{fuerte:de:un:lado}, $F$ is a fort of $G_1$, so $|S_1\cap N_{G_1}[F]|\ge k_1+1$ by Proposition~\ref{k-FPDS}. Moreover, $|S_2|\ge k_2+1$, as noted at the beginning of the proof. Since $N_G[F]=N_{G_1}[F]\cup V(G_2)$, we get $|S\cap N_G[F]|\ge k_1+k_2+2$.

Therefore $S$ is a $(k_1+k_2+1)$-FPDS of $G$ and $\gamma_P^{k_1+k_2+1}(G) \leq |S|=|S_1|+|S_2|$. Taking $S_i$ to be a minimum $k_i$-FPDS of $G_i$ for each $i \in \{1,2\}$ yields the inequality.
\end{proof}

\begin{obs}\label{obs:cotas:incomparables}
The bounds of Propositions~\ref{gamma:k:join:entre:k+1:y:2k+2} and \ref{conjeduda} are incomparable. On the one hand, let $G_1=G_2=K_{1,n}$ with $n\geq 3$ and $k_1=k_2=1$, so that $k_1+k_2+1=3$. Since $\gamma_P^1(K_{1,n})=n$ (see \citet{Bjorkman2023} and Proposition~\ref{prop10estrella}), Proposition~\ref{conjeduda} gives $\gamma_P^3(G_1\oplus G_2)\leq 2n$, whereas, since each star has $n+1\geq 4$ vertices, Proposition~\ref{gamma:k:join:entre:k+1:y:2k+2} with $k=3$ gives $\gamma_P^3(G_1\oplus G_2)\leq 8$; for large $n$, the difference between the two bounds is arbitrarily large.
On the other hand, let $G_1=G_2=K_m$ and $k_1,k_2\in\mathbb{Z}_+$ with $k_1+k_2+2\leq m$, and let $k=k_1+k_2+1$. Since each vertex of a complete graph is a PDS by itself, $\gamma_P^j(K_m)=j+1$ for every $j\leq m-1$. Thus, Proposition~\ref{conjeduda} gives $\gamma_P^k(K_m\oplus K_m)\leq k_1+k_2+2=k+1$, which coincides with the lower bound of Remark~\ref{al-menos-k+1-vertices}, whereas Proposition~\ref{gamma:k:join:entre:k+1:y:2k+2} (applicable since $m\geq k+1$) only gives $\gamma_P^k(K_m\oplus K_m)\leq 2(k+1)$. In particular, the bound of Proposition~\ref{conjeduda} is tight.
\end{obs}

Remark~\ref{obs:cotas:incomparables} motivates the following result, which combines the bounds of Propositions~\ref{gamma:k:join:entre:k+1:y:2k+2} and \ref{conjeduda}.

\begin{coro}
Let $k_1,k_2 \in \mathbb{Z}_+$, let $k = k_1 + k_2 + 1$, and let $G_1$, $G_2$ be graphs with at least $k+1$ vertices such that $(G_1,k_1)$ and $(G_2,k_2)$ are feasible. Then $$\gamma_P^{k}(G_1 \oplus G_2) \leq \min \left\{ 2(k+1), \;\gamma_P^{k_1}(G_1) + \gamma_P^{k_2}(G_2)\right\}.$$
\end{coro}

\subsection{The reduced graph}\label{subsec:reducido}
By Corollary~\ref{corolario2}, if $G_i$ has isolated vertices, then $(G_i,k)$ is infeasible for every $k\ge1$, even if the join is feasible.
For example, let $G=K_2\cup K_1$, the instance $(G,1)$ is infeasible, but $(G\oplus K_1,1)$ is feasible. In this example it suffices to remove the isolated vertex of $G$ to obtain a feasible instance $(K_2,1)$.
To handle these cases we introduce the following reduced graph.

Given a graph $G$, we define:
$$
\widehat{G} =
\begin{cases}
G-v, & \text{if } G \neq K_1 \text{ and } v \text{ is an isolated vertex of } G,\\
G, & \text{otherwise.}
\end{cases}
$$
Since $G-u = G-v$ for any two isolated vertices $u,v$ of $G$, $\widehat G$ is well defined up to isomorphism. Note that only one isolated vertex is removed, so if $G$ has two or more, $\widehat G$ still has isolated vertices. Moreover, $|V(\widehat G)|\geq 1$ for every graph $G$.
We now give some elementary properties of the reduced graph, which will be useful in proving later results.

If $(G,k)$ is feasible for some $k\ge 1$, then $G$ has no isolated vertices by Corollary~\ref{corolario2}, and hence $\widehat{G}=G$. Conversely, if $G$ has isolated vertices, then $(G,k)$ is infeasible for every $k\ge 1$, although $(\widehat{G},k)$ may be feasible. The reduced graph is useful precisely in this situation.

\begin{obs}\label{obs.aislado}
Let $G$ be a graph and let $v \in I(G)$.
\begin{enumerate}[label=(\alph*),ref=\alph*]
\item\label{fuerte.menos.aislado} The forts of $G$ are $\{v\}$ and the sets $F$ and $F\cup\{v\}$, where $F$ is a fort of $G-v$. Indeed, $\{v\}$ is a fort since no vertex has a neighbor in it, and every vertex $w\neq v$ has the same neighbors in $F$, $F\setminus\{v\}$ and $F\cup\{v\}$, for any $F\subseteq V(G)$. Moreover, if $F\neq\{v\}$ is a fort of $G$, then $F\setminus\{v\}\neq\emptyset$. In particular, for every fort $F$ of $G$ with $|F|\geq2$, $F\setminus\{v\}$ is a fort of $G - v$.
\item\label{PDS.hat.G} By Remark~\ref{fpds.componentes.conexas}, $S\subseteq V(G)$ is a PDS of $G$ if and only if $v\in S$ and $S\setminus\{v\}$ is a PDS of $G-v$. Hence $\gamma_P(G)=\gamma_P(G-v)+1$.
\end{enumerate}
In particular, if $G\neq K_1$ and $v$ is the isolated vertex removed to obtain $\widehat G$, then $\widehat G=G-v$. In this case, by~\eqref{fuerte.menos.aislado}, $F\setminus\{v\}$ is a fort of $\widehat G$ for every fort $F$ of $G$ with $|F|\geq2$, and by~\eqref{PDS.hat.G}, $\gamma_P(G)=\gamma_P(\widehat G)+1$.
\end{obs}

The next result relates the $k$-FPDSs of the reduced operands to those of the join.

\begin{prop}\label{FPDS:G1:hat:impies:FPDS:join}
Let $G_1$ and $G_2$ be graphs and $k \in \mathbb{Z}_+$.
If $S$ is a $k$-FPDS of $\widehat G_i$ for some $i \in \{1,2\}$, then $S$ is a $k$-FPDS of $G_1 \oplus G_2$.
Consequently, if $(\widehat G_i, k)$ is feasible, then $\gamma_P^k(G_1 \oplus G_2) \leq \gamma_P^k(\widehat G_i)$.
\end{prop}

\begin{proof}
Without loss of generality, assume $i=1$. Let $S$ be a $k$-FPDS of $\widehat G_1$, $G=G_1\oplus G_2$, and $M=N_G[F]\in\mathcal{M}(G)$, where $F$ is a fort of $G$. By Proposition~\ref{k-FPDS}, it suffices to prove that $|S\cap M|\geq k+1$.

\emph{Case $F\cap V(G_2)\neq\emptyset$.} Then $V(\widehat G_1)\subseteq M$, so $S\cap M=S$, and $|S|\geq k+1$ since $S$ is a $k$-FPDS of $\widehat G_1$.

\emph{Case $F\cap V(G_2)=\emptyset$.} By Lemma~\ref{fuerte:de:un:lado}, $F$ is a fort of $G_1$ with $|F|\geq2$. Let $F'=F\cap V(\widehat G_1)$. If $\widehat G_1=G_1$, then $F'=F$. Otherwise, $\widehat G_1=G_1-v$ for an isolated vertex $v$ of $G_1$, and $F'=F\setminus\{v\}$ is a fort of $\widehat G_1$ by Remark~\ref{obs.aislado}\eqref{fuerte.menos.aislado}. In both cases, $F'$ is a fort of $\widehat G_1$, and since $N_{\widehat G_1}[F']\subseteq N_G[F']\subseteq M$, Proposition~\ref{k-FPDS} yields
$$|S\cap M|\geq|S\cap N_{\widehat G_1}[F']|\geq k+1.$$

Finally, taking $S$ with $|S|=\gamma_P^k(\widehat G_1)$, we obtain $\gamma_P^k(G_1\oplus G_2)\leq\gamma_P^k(\widehat G_1)$.
\end{proof}

\begin{coro}\label{cor:operacionjoin}
Let $G_1$ and $G_2$ be graphs, $k\in\mathbb{Z}_+$ and $i\in\{1,2\}$.
\begin{enumerate}
\item If $\widehat{G}_i=G_i$, then every $k$-FPDS of $G_i$ is a $k$-FPDS of $G_1\oplus G_2$. In particular, $\gamma_P^k(G_1\oplus G_2)\le\gamma_P^k(G_i)$.
\item If $\widehat{G}_i=G_i-v$ with $v\in I(G_i)$, then for every PDS $S$ of $G_i$ we have $v\in S$, and $S\setminus\{v\}$ is a PDS of $G_1\oplus G_2$. In particular, $\gamma_P(G_1\oplus G_2)\le\gamma_P(G_i)-1$.
\end{enumerate}
\end{coro}
\begin{proof}
Item 1 is Proposition~\ref{FPDS:G1:hat:impies:FPDS:join} with $\widehat{G}_i=G_i$. For item 2, by Remark~\ref{obs.aislado}\eqref{PDS.hat.G}, $v\in S$ and $S\setminus\{v\}$ is a PDS of $\widehat{G}_i$; the claim follows from Proposition~\ref{FPDS:G1:hat:impies:FPDS:join} with $k=0$.
\end{proof}
Item 2 is stated only for $k=0$ because, if $G_i$ has an isolated vertex, then $(G_i,k)$ is infeasible for every $k\ge 1$ by Corollary~\ref{corolario2}.

\begin{obs}\label{obs:cota:universal}
Let $G$ be a graph and $k \in \mathbb{N}$. Since the instance $(K_1,k)$ is not feasible, Proposition~\ref{FPDS:G1:hat:impies:FPDS:join} applied to $G\oplus K_1$ guarantees that, if $(\widehat G,k)$ is feasible, then $\gamma_P^k(G \oplus K_1) \le \gamma_P^k(\widehat G)$.
This bound is tight, since it is attained, for example, when $G$ is a complete graph $K_n$ with $n \geq k+1$.

However, the difference $\gamma_P^k(\widehat G)- \gamma_P^k(G\oplus K_1)$ can be arbitrarily large. Consider the star $G = K_{1,n}$ with $n \geq 2$ and $k=1$. As illustrated by \citet{Bjorkman2023}, $\gamma_P^1(K_{1,n})=n$: if the center fails, all leaves but at most one must belong to the set. In Proposition~\ref{prop10estrella} we prove this fact differently, from the results on the addition of a universal vertex. On the other hand, $\gamma_P^1(K_{1,n} \oplus K_1)= 2$, since the set formed by the vertex of $K_1$ and the center of $K_{1,n}$ is a $1$-FPDS of $K_{1,n} \oplus K_1$. Since $K_{1,n}$ has no isolated vertices, $\widehat K_{1,n}=K_{1,n}$ and, therefore,
$$
\gamma_P^1(K_{1,n}) - \gamma_P^1(K_{1,n} \oplus K_1)=n-2.
$$
Note that Proposition~\ref{gamma:k:join:entre:k+1:y:2k+2} cannot be applied in this example, since $K_1$ has fewer than $k+1=2$ vertices. Instead, Proposition~\ref{conjeduda} with $k_1=k_2=0$ gives $\gamma_P^1(K_{1,n}\oplus K_1)\leq\gamma_P(K_{1,n})+\gamma_P(K_1)=2$, so its bound is tight in this case.
\end{obs}

The following theorem characterizes the PDSs of $G_1\oplus G_2$ in terms of $G_1$ and $G_2$.

\begin{teo}\label{pds.G.a.partir.de.Gi}
Let $G_1$ and $G_2$ be graphs, $G = G_1 \oplus G_2$ and $S \subseteq V(G)$. Then $S$ is a PDS of $G$ if and only if at least one of the following conditions holds:
\begin{enumerate}
    \item $S$ is mixed;
    \item $S$ is a PDS of $G_i$ for some $i \in \{1,2\}$;
    \item for some $i \in \{1,2\}$, $G_i \neq K_1$, there is a unique $v \in I(G_i) \setminus S$, and $S \cup \{v\}$ is a PDS of $G_i$.
\end{enumerate}
\end{teo}

\begin{proof}
By Proposition~\ref{PDS}, $S$ is a PDS of $G$ if and only if $S\cap N_G[F]\neq\emptyset$ for every fort $F$ of $G$. In particular, every superset of a PDS of $G$ is a PDS of $G$.

We first prove that any of conditions 1--3 implies that $S$ is a PDS of $G$. If $S$ is mixed, then $N_G[S]=V(G)$, so $N_G[S]\cap F = F \neq\emptyset$, or equivalently $S\cap N_G[F]\neq\emptyset$, for every fort $F$ of $G$.
Under conditions 2 or 3, assume without loss of generality that $i=1$. By Proposition~\ref{FPDS:G1:hat:impies:FPDS:join} with $k=0$, it suffices to show that $S$ contains a PDS of $\widehat G_1$.
Under condition 2, this holds trivially if $\widehat G_1=G_1$; otherwise, $\widehat G_1=G_1-u$ for some $u\in I(G_1)$, and $S\setminus\{u\}$ is a PDS of $\widehat G_1$ by Remark~\ref{obs.aislado}\eqref{PDS.hat.G}.
Under condition 3, we may choose $v$ as the vertex removed to obtain $\widehat G_1$, so that $\widehat G_1=G_1-v$, and $S$ is a PDS of $\widehat G_1$ by Remark~\ref{obs.aislado}\eqref{PDS.hat.G} applied to $S\cup\{v\}$.

Conversely, suppose that $S$ is a PDS of $G$. If $S$ is mixed, condition 1 holds, so assume without loss of generality that $S\subseteq V(G_1)$.

We first analyze the forts of $G_1$. Let $F$ be a fort of $G_1$.
If $|F|\geq2$, then $F$ is a fort of $G$ by Lemma~\ref{fuerte:de:un:lado}, so $S\cap N_G[F]\neq\emptyset$ by Proposition~\ref{PDS}.
Since $N_G[F]=N_{G_1}[F]\cup V(G_2)$ and $S\subseteq V(G_1)$, we get $S\cap N_{G_1}[F]\neq\emptyset$.
If $|F|=1$, then $F=\{u\}$ for some $u\in I(G_1)$, and $S'\cap N_{G_1}[F]\neq\emptyset$ for any $S'$ containing $u$.
Therefore, by Proposition~\ref{PDS}, every $S'\subseteq V(G_1)$ with $S\cup I(G_1)\subseteq S'$ is a PDS of $G_1$.

\emph{Case $I(G_1)\subseteq S$.} Then $S$ is a PDS of $G_1$, and condition 2 holds.

\emph{Case $I(G_1)\not\subseteq S$.} We show that condition 3 holds. First, $G_1\neq K_1$, since otherwise $S=\emptyset$, which is not a PDS of $G$. Next, suppose that $G_1$ has two distinct isolated vertices $v_1,v_2\notin S$. Then $\{v_1,v_2\}$ is a fort of $G$, and $N_G[\{v_1,v_2\}]=\{v_1,v_2\}\cup V(G_2)$ is disjoint from $S$, contradicting Proposition~\ref{PDS}. Hence there is a unique $v\in I(G_1)\setminus S$, so $I(G_1)\subseteq S\cup\{v\}$, and therefore $S\cup\{v\}$ is a PDS of $G_1$.
\end{proof}

Combining Theorem~\ref{pds.G.a.partir.de.Gi} with Remark~\ref{obs.aislado}\eqref{PDS.hat.G}, the following corollary restates the characterization of the PDSs of $G_1\oplus G_2$ in terms of the reduced graphs $\widehat G_1$ and $\widehat G_2$.

\begin{coro}\label{pds.G.a.partir.de.hat.Gi}
Let $G_1$ and $G_2$ be graphs, $G = G_1 \oplus G_2$ and $S \subseteq V(G)$. Then $S$ is a PDS of $G$ if and only if at least one of the following conditions holds:
\begin{enumerate}
    \item $S$ is mixed.
    \item $S$ is a PDS of $\widehat G_i$ for some $i \in \{1,2\}$.
    \item For some $i \in \{1,2\}$, $\widehat G_i = G_i - u$, $u \in S$, and $S \setminus \{u\}$ is a PDS of $\widehat G_i$.
    \item For some $i \in \{1,2\}$, $\widehat G_i = G_i - u$, $u \in S$, there is a unique $v \in I(\widehat G_i) \setminus S$, and $(S \setminus \{u\}) \cup \{v\}$ is a PDS of $\widehat G_i$.
\end{enumerate}
\end{coro}
\begin{proof}
It suffices to fix $i\in\{1,2\}$ and assume $S\subseteq V(G_i)$. If $\widehat G_i=G_i$, then condition~3 of Theorem~\ref{pds.G.a.partir.de.Gi} cannot hold, and the statement follows. Otherwise, $\widehat G_i=G_i-u$ with $u\in I(G_i)$, $G_i\neq K_1$, and $I(\widehat G_i)=I(G_i)\setminus\{u\}$. If $u\in S$, then $v\neq u$ in condition~3 of Theorem~\ref{pds.G.a.partir.de.Gi}, and by Remark~\ref{obs.aislado}\eqref{PDS.hat.G} conditions~2 and~3 there are equivalent to conditions~3 and~4 here. If $u\notin S$, then $S$ is not a PDS of $G_i$, the vertex $v$ in condition~3 of Theorem~\ref{pds.G.a.partir.de.Gi} must be $u$, and by Remark~\ref{obs.aislado}\eqref{PDS.hat.G} that condition is equivalent to condition~2 here.
\end{proof}

Corollary~\ref{pds.G.a.partir.de.hat.Gi} in the particular case $|S| = 1$ reduces to the following result. This is because conditions 1 and 3 cannot occur and, in condition 4, the set $\{v\}$, with $v$ an isolated vertex of $\widehat G_i$, can only be a PDS of $\widehat G_i$ when $\widehat G_i = K_1$.

\begin{coro}\label{pds.G.a.partir.de.hat.Gi.cuando.S.singleton}
Let $G_1$ and $G_2$ be graphs, $G = G_1 \oplus G_2$ and $w \in V(G_i)$ for some $i \in \{1,2\}$. Then $\{w\}$ is a PDS of $G$ if and only if $\{w\}$ is a PDS of $\widehat G_i$ or $G_i = \overline{K_2}$.
\end{coro}

\subsection{Graphs with a universal vertex}
In this section we study the case in which one of the operands of the join is $K_1$, that is, the addition of a universal vertex, which we denote by $u$.

The following result extends
Lemma~\ref{lema:universal:sin:aislados} of Section~\ref{subsec:cliquewidth} to graphs with isolated vertices by means of the reduced graph, since $\widehat G=G$ when $G$ has no isolated vertices.

\begin{prop}\label{universal:valor}
Let $k \in \mathbb{N}$ and $G$ be a graph such that $(\widehat G,k-1)$ is a feasible instance. Then $$\gamma_P^k(G \oplus K_1) = \gamma_P^{k-1}(\widehat G) + 1.$$
\end{prop}
\begin{proof}
For the upper bound, let $S$ be a minimum $(k-1)$-FPDS of $\widehat G$ and let $S'=S\cup\{u\}$. By Proposition~\ref{FPDS:G1:hat:impies:FPDS:join}, $S$ is a $(k-1)$-FPDS of $G\oplus K_1$. Let $U\subseteq S'$ with $|U|\leq k$. If $u\notin U$, then $S'\setminus U$ is a PDS of $G\oplus K_1$ because it contains the universal vertex $u$. If $u\in U$, then $S'\setminus U=S\setminus(U\setminus\{u\})$ with $|U\setminus\{u\}|\leq k-1$, which is a PDS of $G\oplus K_1$. Thus, $S'$ is a $k$-FPDS of $G\oplus K_1$; in particular, $(G\oplus K_1,k)$ is feasible and $\gamma_P^k(G\oplus K_1)\leq\gamma_P^{k-1}(\widehat G)+1$.

For the lower bound, let $S$ be a minimum $k$-FPDS of $G\oplus K_1$. Since $u$ belongs to every fort neighborhood of $G\oplus K_1$, replacing a vertex of $S$ by $u$ does not decrease $|S\cap M|$ for any $M\in\mathcal{M}(G\oplus K_1)$; by Proposition~\ref{k-FPDS}, we may assume that $u\in S$.

\emph{Case $k=1$.} The set $T=S\setminus\{u\}\subseteq V(G)$ is a nonempty, non-mixed PDS of $G\oplus K_1$. We apply Corollary~\ref{pds.G.a.partir.de.hat.Gi} with $G_1=G$ and $G_2=K_1$. The conditions with $i=2$ cannot hold, since $T\cap V(K_1)=\emptyset$ and $\widehat{K_1}=K_1$. Therefore, either $T$ is a PDS of $\widehat G$, or $\widehat G=G-w$ with $w\in T$ and one of the sets $T\setminus\{w\}$ or $(T\setminus\{w\})\cup\{v\}$ is a PDS of $\widehat G$, for some $v \in I(\widehat G) \setminus T$. In all cases, $\widehat G$ has a PDS with at most $|T|$ vertices, and thus $\gamma_P(\widehat G)\leq|S|-1$.

\emph{Case $k\geq 2$.} Since $(\widehat G,k-1)$ is feasible and $k-1\geq 1$, $\widehat G$ has no isolated vertices (Corollary~\ref{corolario2}). Hence, either $\widehat G=G$, or $G$ has a unique isolated vertex $w$ and $\widehat G=G-w$.
Let $S'=S\cap V(\widehat G)$ and let $F$ be a fort of $\widehat G$.
Since $\widehat G$ has no isolated vertices, $|F|\geq 2$, and by Remark~\ref{obs.aislado}\eqref{fuerte.menos.aislado}, $F$ is a fort of $G$ and,
by Lemma~\ref{fuerte:de:un:lado}, also of $G\oplus K_1$.
Moreover, if $w$ exists, $w\notin N_{G\oplus K_1}[F]$, since its only neighbor $u$ does not belong to $F$; therefore, $N_{G\oplus K_1}[F]=N_{\widehat G}[F]\cup\{u\}$ and, by Proposition~\ref{k-FPDS},
$$|S'\cap N_{\widehat G}[F]|=|S\cap N_{G\oplus K_1}[F]|-1\geq k.$$
Again by Proposition~\ref{k-FPDS}, $S'$ is a $(k-1)$-FPDS of $\widehat G$, and thus $\gamma_P^{k-1}(\widehat G)\leq|S'|\leq|S|-1$.
\end{proof}

In particular, Proposition~\ref{universal:valor} applies whenever $(G,k)$ is feasible, since then $\widehat G=G$ and $(G,k-1)$ is feasible. However, the feasibility of $(G\oplus K_1,k)$ does not imply that of $(G,k)$, as shown by $G=K_1$ and $k=1$.

We now strengthen this result for specific values of $k$ by removing its feasibility hypothesis. For $k=1$, this hypothesis always holds, since $(\widehat G,0)$ is feasible, and we obtain the following corollary.

\begin{coro}\label{coro.gamma1.G.join.K1}
For every graph $G$, $\gamma_P^1(G \oplus K_1) = \gamma_P(\widehat G) + 1$.
\end{coro}

As an application, we compute $\gamma_P^k$ for the stars $K_{1,n}=\overline{K_n}\oplus K_1$, which show that the feasibility hypotheses of this section cannot be dropped in general.

\begin{prop}\label{prop10estrella}
Let $K_{1,n}$ be the star graph with $n \geq 2$. Then:
\begin{enumerate}
    \item $\gamma_P(K_{1,n}) = 1$;
    \item $\gamma_P^1(K_{1,n}) = n$;
    \item $\gamma_P^2(K_{1,n}) = n+1$;
    \item the instance $(K_{1,n}, k)$ is infeasible for $k \geq 3$.
\end{enumerate}
\end{prop}
\begin{proof}
Item~1 is immediate.

2. Since $K_{1,n}=\overline{K}_n\oplus K_1$ and $\widehat{\overline{K}}_n=\overline{K}_{n-1}$, Corollary~\ref{coro.gamma1.G.join.K1} gives $\gamma_P^1(K_{1,n})=\gamma_P(\overline{K}_{n-1})+1=n$.

3. Since $K_{1,n}$ is connected and has $n+1\ge 3$ vertices, $(K_{1,n},2)$ is feasible by Proposition~\ref{fpds-k1-factible}. Hence, by  item 2, Proposition~\ref{pai.cota}, and Remark \ref{obs2}, $n=\gamma_P^1(K_{1,n})<\gamma_P^2(K_{1,n})\le|V(K_{1,n})|=n+1$, and the equality follows.

4. Proposition~\ref{fpds-k3-infactible} gives infeasibility for $k=3$. Hence, by Remark~\ref{al-menos-k+1-vertices}, $(K_{1,n},k)$ is infeasible for $k\geq3$.
\end{proof}

For $k=2$, Proposition~\ref{universal:valor} cannot always be applied, since $(\widehat G, 1)$ may be infeasible even though $(G \oplus K_1, 2)$ is feasible whenever $|V(G)|\ge2$.
This happens when $\widehat G$ has isolated vertices (Corollary~\ref{corolario2}), which motivates the following more general result.

\begin{prop}\label{prop.gamma.2.G.join.K1}
Let $G=(V,E)$ be a graph with $|V|\ge2$ and let $I=I(G)$ be its set of isolated vertices. Then
$$\gamma_P^2(G \oplus K_1) =
\begin{cases}
|I| + 1 & \text{if } I = V,\\
\gamma_P^1(G \setminus I) + 1 & \text{if } |I|\le 1,\\
\gamma_P^1(G \setminus I) + |I| + 1 & \text{if } 2\leq |I|< |V|.
\end{cases}
$$
\end{prop}
\begin{proof}
By Proposition~\ref{fpds-k2-infactible}, $(G\oplus K_1,2)$ is feasible, since $G\oplus K_1$ is connected and has at least three vertices.

First suppose that $|I|=|V|=n$, that is, $G=\overline{K}_{n}$ and $G\oplus K_1=K_{1,n}$. By Proposition~\ref{prop10estrella}, $\gamma_P^2(G \oplus K_1) = |I| + 1$.

Now suppose that $|I|\leq 1$. Since $|V| \geq 2$ by hypothesis, $\widehat{G} = G \setminus I$ and $\widehat{G}$ has no isolated vertices. By Corollary~\ref{corolario2}, $(\widehat G,1)$ is feasible and by Proposition~\ref{universal:valor}
$\gamma_P^2(G \oplus K_1) = \gamma_P^1(\widehat G) + 1 = \gamma_P^1(G \setminus I) + 1$.

Finally, suppose that $2\le|I|<|V|$. Observe that $(G\setminus I,1)$ is feasible by Corollary~\ref{corolario2}, since $G\setminus I$ has no isolated vertices and $|V(G\setminus I)|\geq 1$ because $|I|<|V|$.

Let $S$ be a minimum $2$-FPDS of $G\oplus K_1$ and $v,w\in I$ be distinct. The set $F=\{v,w\}$ is a fort of $G\oplus K_1$ and, by Proposition~\ref{k-FPDS}, $S$ contains at least three vertices of $N_{G\oplus K_1}[F]=\{u,v,w\}$, that is, $\{u,v,w\}\subseteq S$. Since $v$ and $w$ are arbitrary, it follows that $I\cup\{u\}\subseteq S$.

Let $A = S\setminus (I\cup \{u\}) \subseteq V(G \setminus I)$ and $F$ be a fort of $G \setminus I$.
Since $G \setminus I$ has no isolated vertices, $|F| \geq 2$ and $F$ is also a fort of $G$ (by the same argument as in Remark~\ref{obs.aislado}\eqref{fuerte.menos.aislado}).
By Lemma~\ref{fuerte:de:un:lado}, $F$ is a fort of $G \oplus K_1$.
Since $S$ is a 2-FPDS of $G \oplus K_1$,
$$3 \leq |S \cap N_{G \oplus K_1}[F]| = |S \cap (\{u\} \cup N_{G\setminus I}[F])|.$$
Since $S = A \cup I \cup \{u\}$ and $A \subseteq V(G\setminus I)$, it follows that $|A \cap N_{G\setminus I}[F]| \geq 2$.
By Proposition~\ref{k-FPDS}, this proves that $A$ is a 1-FPDS of $G \setminus I$. Consequently,
$$\gamma_P^{2}(G\oplus K_1) = |S| = |A| + |I| + 1 \geq \gamma_P^{1}(G\setminus I)+|I|+1.$$

To prove the other inequality, let $A$ be a minimum $1$-FPDS of $G\setminus I$ and let $S=A\cup I\cup\{u\}$.

Since $|V|\geq 2$, by Proposition~\ref{k-FPDS.join} it suffices to show that $|S\cap N_{G\oplus K_1}[F]|\geq 3$ for every non-mixed fort $F$ of $G\oplus K_1$. Since $\{u\}$ is not a fort of $G\oplus K_1$, by Lemma~\ref{fuerte:de:un:lado} these are exactly the forts $F$ of $G$ with $|F|\geq 2$, and they satisfy $N_{G\oplus K_1}[F]=N_G[F]\cup\{u\}$.

If $|F\cap I|\geq 2$, then $|S\cap N_{G\oplus K_1}[F]|\geq 3$, since $I\cup\{u\}\subseteq S$. Otherwise, $|F\cap I|\leq 1$ and, since $|F|\geq 2$, the set $F'=F\setminus I$ is nonempty. Applying Remark~\ref{obs.aislado}\eqref{fuerte.menos.aislado} successively to the vertices of $I$, we obtain that $F'$ is a fort of $G\setminus I$. Since $A$ is a $1$-FPDS of $G\setminus I$, $|A\cap N_{G\setminus I}[F']|\geq 2$ by Proposition~\ref{k-FPDS}. Moreover, $N_{G\setminus I}[F']\cup\{u\}\subseteq N_{G\oplus K_1}[F]$ and $u\in S\setminus A$, so
$$|S\cap N_{G\oplus K_1}[F]|\geq |A\cap N_{G\setminus I}[F']|+1\geq 3.$$
Therefore, $S$ is a $2$-FPDS of $G\oplus K_1$ and
\[\gamma_P^{2}(G\oplus K_1)\leq |S|=|A|+|I|+1=\gamma_P^{1}(G\setminus I)+|I|+1.\qedhere\]
\end{proof}

For $k=3$, the feasibility of $(G\oplus K_1,3)$ can be characterized in terms of the structure of $G$ by means of Proposition~\ref{fpds-k3-infactible}.

\begin{coro}\label{coro.factibilidad.G.join.K1}
Let $G=(V,E)$ be a graph and let $I=I(G)$ be its set of isolated vertices. Then $(G\oplus K_1,3)$ is feasible if and only if:
\begin{enumerate}
    \item $|V|\ge3$; and
    \item $|I|\le1$; and
    \item $G$ has no connected components isomorphic to $K_2$.
\end{enumerate}
In that case, $\gamma_P^3(G\oplus K_1)=\gamma_P^2(\widehat G)+1$.
\end{coro}
\begin{proof}
The graph $G\oplus K_1$ is connected and has $|V|+1$ vertices, so condition 1 of Proposition~\ref{fpds-k3-infactible} is equivalent to $|V|\geq 3$. Assume then that $|V|\geq 3$. Since $u$ is universal and has degree $|V|\geq 3$, the pendant vertices of $G\oplus K_1$ are exactly the isolated vertices of $G$, and all of them hang from $u$. Hence, condition 2 of Proposition~\ref{fpds-k3-infactible} is equivalent to $|I|\leq 1$. Similarly, every hanging $K_3$ hangs from $u$, and its other two vertices form a connected component of $G$ isomorphic to $K_2$; conversely, each such component yields a $K_3$ hanging from $u$. Hence, condition 3 of Proposition~\ref{fpds-k3-infactible} is equivalent to $G$ having no connected components isomorphic to $K_2$. This proves the equivalence, and the formula follows from Proposition~\ref{(Ghat,k-1)factible}. \end{proof}

For $k=3$, we need an auxiliary result. By Proposition~\ref{universal:valor}, the feasibility of $(\widehat G,k-1)$ implies that of $(G\oplus K_1,k)$. We now prove that the converse holds for $k\geq 3$, unlike the case $k=2$.

\begin{prop}\label{(Ghat,k-1)factible}
Let $G$ be a graph and $k\geq 3$ an integer. If $(G\oplus K_1,k)$ is feasible, then $\gamma_P^k(G\oplus K_1)=\gamma_P^{k-1}(\widehat G)+1$.
\end{prop}
\begin{proof}
By Proposition~\ref{universal:valor}, it suffices to prove that $(\widehat G,k-1)$ is feasible.
Since $(G\oplus K_1,k)$ is feasible, Remark~\ref{al-menos-k+1-vertices} implies that $|V(G\oplus K_1)|\ge k+1$, and hence $|V(G)|\ge k\ge3$. Therefore, $(G\oplus K_1,3)$ is feasible. By Corollary~\ref{coro.factibilidad.G.join.K1}, $|I(G)|\leq 1$, and hence $\widehat G$ has no isolated vertices.

Let $F$ be a fort of $\widehat G$. Then $|F|\geq 2$. By Remark~\ref{obs.aislado}\eqref{fuerte.menos.aislado}, $F$ is a fort of $G$ and, by Lemma~\ref{fuerte:de:un:lado}, also of $G\oplus K_1$. Moreover, $N_{G\oplus K_1}[F]=N_{\widehat G}[F]\cup\{u\}$, since the vertex removed from $G$, if any, is isolated in $G$ and does not belong to $F$. By Corollary~\ref{INFAC-FORT}, $|N_{\widehat G}[F]|=|N_{G\oplus K_1}[F]|-1\geq k$. Since $F$ is arbitrary, $(\widehat G,k-1)$ is feasible, again by Corollary~\ref{INFAC-FORT}.
\end{proof}

The following theorem gathers the results of this section on the parameter for graphs with a universal vertex.

\begin{teo}\label{teofinalsubseccion}
Let $G=(V,E)$ be a graph and let $I=I(G)$ be its set of isolated vertices.
\begin{enumerate}
\item $\gamma_P(G\oplus K_1)=1$.
\item $\gamma_P^1(G\oplus K_1)=\gamma_P(\widehat G)+1$.
\item $(G\oplus K_1,2)$ is feasible if and only if $|V|\geq 2$. In that case,
$$\gamma_P^2(G\oplus K_1)=
\begin{cases}
|I|+1 & \text{if } I=V,\\
\gamma_P^1(G\setminus I)+1 & \text{if } |I|\leq 1,\\
\gamma_P^1(G\setminus I)+|I|+1 & \text{if } 2\leq |I|<|V|.
\end{cases}$$
\item For every $k\geq 3$, $(G\oplus K_1,k)$ is feasible if and only if $(\widehat G,k-1)$ is feasible. In that case,
$$\gamma_P^k(G\oplus K_1)=\gamma_P^{k-1}(\widehat G)+1.$$
In particular, $(G\oplus K_1,3)$ is feasible if and only if $|V|\geq 3$, $|I|\leq 1$, and $G$ has no connected components isomorphic to $K_2$.
\end{enumerate}
\end{teo}

These results settle the case in which one operand is $K_1$. In the next section we extend the analysis to arbitrary operands.

\subsection{General join graphs}

Motivated by Proposition~\ref{gamma:k:join:entre:k+1:y:2k+2}, which states that $k+1 \leq \gamma_P^k(G_1 \oplus G_2) \leq 2(k+1)$ whenever $G_1$ and $G_2$ each have at least $k+1$ vertices, we aim to give an expression that allows the exact computation of $\gamma_P^k(G_1 \oplus G_2)$ from the structure of $G_1$ and $G_2$.
We now present the results obtained for $k=0$ and $k=1$. For $k=0$, Proposition~\ref{gamma:k:join:entre:k+1:y:2k+2} gives $1\leq\gamma_P(G_1\oplus G_2)\leq 2$ and Theorem~\ref{prop:gamma:join} decides which of the two values is attained. For $k=1$ and operands with at least two vertices, $2\leq\gamma_P^1(G_1\oplus G_2)\leq 4$; Lemmas~\ref{gamma1:join:equal:2} and \ref{prop:fpds-k1=3} characterize when the value is $2$ and when it is $3$, and Theorem~\ref{teo.final.gamma.1.join} summarizes this. These results allow us, in Section~\ref{sec:algoritmo}, to derive a linear-time algorithm for $P_4$-sparse graphs and cographs.
\begin{teo}\label{prop:gamma:join}
Let $G_1$ and $G_2$ be graphs and $G = G_1 \oplus G_2$. Then
$$
\gamma_P(G) =
\begin{cases}
    1 & \text{ if } \gamma_P(\widehat G_1) = 1 \vee \gamma_P(\widehat G_2) = 1,\\
    2 & \text{ otherwise.}
\end{cases}
$$
\end{teo}
\begin{proof}
By Proposition~\ref{gamma:k:join:entre:k+1:y:2k+2}, $1\leq \gamma_P(G) \leq 2$. Suppose first, without loss of generality, that $\gamma_P(\widehat G_1) =1$.
By Proposition~\ref{FPDS:G1:hat:impies:FPDS:join}, $\gamma_P(G) \leq \gamma_P(\widehat G_1) $. Hence, $\gamma_P(G)=1$.

Conversely, suppose that $\gamma_P(G)=1$, that is, there exists a vertex $u \in V(G)$ such that $\{u\}$ is a PDS of $G$.
Without loss of generality, suppose that $u \in V(G_1)$.
By Corollary~\ref{pds.G.a.partir.de.hat.Gi.cuando.S.singleton}, $G_1 = \overline{K_2}$ or $\{u\}$ is a PDS of $\widehat G_1$.
In both cases, $\gamma_P(\widehat G_1) =1$.

Finally, $\gamma_P(G_1 \oplus G_2) = 2$ if and only if $\gamma_P(G_1 \oplus G_2) \neq 1$, which completes the proof.
\end{proof}

\begin{lema} \label{gamma1:join:equal:2}
Let $G_1$ and $G_2$ be graphs and $G = G_1 \oplus G_2$. Then $\gamma^1_P(G) = 2$ if and only if at least one of the following conditions holds:
\begin{enumerate}
    \item $G_1 = \overline{K_2}$ or $G_2 = \overline{K_2}$.
    \item $\gamma_{P}^1(\widehat G_1) = 2$ or $\gamma_{P}^1(\widehat G_2) = 2$.
    \item $\gamma_{P}(\widehat G_1) = \gamma_{P}(\widehat G_2) = 1$.
\end{enumerate}
\end{lema}

\begin{proof}
Suppose first that $\gamma_P^1(G)=2$ and let $\{u,v\}$ be a 1-FPDS of $G$, which implies that $\{u\}$ and $\{v\}$ are both PDSs of $G$. Let $i,j \in \{1,2\}$ be such that $u \in V(G_i)$ and $v \in V(G_j)$. By Corollary~\ref{pds.G.a.partir.de.hat.Gi.cuando.S.singleton}, this implies that $\{u\}$ is a PDS of $\widehat G_i$ or $G_i = \overline{K_2}$ (and similarly for $\{v\}$ and $G_j$).

If $G_i = \overline{K_2}$ or $G_j = \overline{K_2}$, condition 1 holds. It remains to analyze the case where $\{u\}$ is a PDS of $\widehat G_i$ and $\{v\}$ is a PDS of $\widehat G_j$.
If $i = j$, then $\{u,v\}$ is a 1-FPDS of $\widehat G_i$, that is, $\gamma^1_P(\widehat G_i) = 2$, and condition 2 holds.
Otherwise, if $i \neq j$, condition 3 holds, since $\gamma_P(\widehat G_i) = \gamma_P(\widehat G_j) = 1$.

\medskip

Conversely, suppose that at least one of conditions 1--3 holds. By Proposition~\ref{fpds-k1-factible}, the instance $(G,1)$ is feasible and, by Remark~\ref{al-menos-k+1-vertices}, $\gamma_P^1(G)\ge2$. We now prove that each of conditions 1--3 implies $\gamma_P^1(G) \leq 2$, and since $\gamma_P^1(G)\ge2$, it follows that $\gamma_P^1(G) = 2$.

Suppose that condition 1 holds, that is, without loss of generality, $G_1 = \overline{K_2}$, and let $u$ and $v$ be its only two vertices. By Corollary~\ref{pds.G.a.partir.de.hat.Gi.cuando.S.singleton}, $\{u\}$ and $\{v\}$ are both PDSs of $G$. Therefore, $\{u,v\}$ is a 1-FPDS of $G$, that is, $\gamma_P^1(G) \leq 2$.

In the second case, without loss of generality, suppose that $\gamma_P^1(\widehat G_1)=2$. By Proposition~\ref{FPDS:G1:hat:impies:FPDS:join}, $\gamma_P^1(G)\le \gamma_P^1(\widehat G_1)=2$.

Finally, suppose that $\gamma_P(\widehat G_1) = \gamma_P(\widehat G_2) = 1$, that is, for each $i \in \{1,2\}$ there exists a vertex $v_i \in V(\widehat G_i)$ such that $\{v_i\}$ is a PDS of $\widehat G_i$. By Proposition~\ref{FPDS:G1:hat:impies:FPDS:join}, $\{v_i\}$ is a PDS of $G$. Therefore, $\{v_1,v_2\}$ is a 1-FPDS of $G$, that is, $\gamma_P^1(G) \leq 2$.
\end{proof}

\begin{lema}\label{prop:fpds-k1=3}
Let $G_1$, $G_2$ be graphs with at least two vertices each and $G = G_1 \oplus G_2$ such that $\gamma_P^1(G) > 2$. Then $\gamma_P^1(G) = 3$ if and only if $\min\{\gamma_P(\widehat{G}_1),\, \gamma_P(\widehat G_2)\} \le 2$.
\end{lema}

\begin{proof}
Since the statement is symmetric in $G_1$ and $G_2$, we may exchange their roles whenever convenient.

Suppose first that $\gamma_P^1(G) = 3$, and let $\{w_1,w_2,w_3\}$ be a 1-FPDS of $G$. Then each of the sets $\{w_1,w_2\}$, $\{w_1,w_3\}$ and $\{w_2,w_3\}$ is a PDS of $G$. Some $V(G_i)$ contains at least two of these vertices. By symmetry, and after relabeling them, we may assume that $w_1,w_2\in V(G_1)$. Let $S=\{w_1,w_2\}$.

If $S\subseteq V(\widehat G_1)$, then, since $S$ is a PDS of $G$, by Corollary~\ref{pds.G.a.partir.de.hat.Gi} the only option is that $S$ is a PDS of $\widehat G_1$, and thus $\gamma_P(\widehat G_1)\leq 2$.
Otherwise, $\widehat G_1 = G_1 - w$ with $w \in S$; after relabeling, $w = w_1$. By Corollary~\ref{pds.G.a.partir.de.hat.Gi}, either (i) $\{w_2\}$ is a PDS of $\widehat G_1$, or (ii) there is a unique $v \in I(\widehat G_1) \setminus S$ such that $\{w_2,v\}$ is a PDS of $\widehat G_1$. In both cases, $\gamma_P(\widehat G_1) \leq 2$.

Conversely, by symmetry we may assume that $\gamma_P(\widehat G_1) \le 2$.
By Remark~\ref{obs2},
$\gamma_P^1(G) \ge 2$, and since $\gamma_P^1(G) > 2$ by hypothesis, we have $\gamma_P^1(G) \ge 3$. It thus suffices to exhibit a $1$-FPDS of $G$ of cardinality $3$ to conclude that $\gamma_P^1(G) = 3$.

We first analyze the case $\gamma_P(\widehat G_1) = 2$. Let $\{u,v\}$ be a PDS of $\widehat G_1$ and let $w$ be an arbitrary vertex of $V(G_2)$. Consider the set $S_1 = \{u,v,w\}$.
Condition 1 of Corollary~\ref{pds.G.a.partir.de.hat.Gi} implies that $\{u,w\}$ and $\{v,w\}$ are both PDSs of $G$.
In turn, condition 2 of Corollary~\ref{pds.G.a.partir.de.hat.Gi} implies that $\{u,v\}$ is a PDS of $G$.
Therefore, $S_1$ is a 1-FPDS of $G$.

In the remaining case, $\gamma_P(\widehat G_1) = 1$. Let $\{u\}$ be a PDS of $\widehat G_1$, $v \in V(G_1) \setminus \{u\}$ (which exists since $|V(G_1)| \geq 2$), and $w$ an arbitrary vertex of $V(G_2)$. Consider the set $S_2 = \{u,v,w\}$.
Condition 1 of Corollary~\ref{pds.G.a.partir.de.hat.Gi} implies that $\{u,w\}$ and $\{v,w\}$ are both PDSs of $G$.
In turn, condition 2 of Corollary~\ref{pds.G.a.partir.de.hat.Gi} implies that $\{u\}$ is a PDS of $G$ and, consequently, $\{u,v\}$ is also a PDS of $G$.
Therefore, $S_2$ is a 1-FPDS of $G$.
\end{proof}

\begin{teo}\label{teo.final.gamma.1.join}
Let $G_1$ and $G_2$ be graphs with at least two vertices each and $G = G_1 \oplus G_2$. Then
$$\gamma^1_P(G) = \begin{cases} 2 & \text{if } G_i=\overline{K_2} \text{ or } \gamma_P^{1}(\widehat G_i)=2 \text{ for some } i\in\{1,2\},\\
  & \text{or } \gamma_P(\widehat G_1)=\gamma_P(\widehat G_2)=1;\\[2pt]
3 & \text{if }\gamma_P^1(G) > 2\text{ and }  \min\{\gamma_P(\widehat{G}_1),\, \gamma_P(\widehat G_2)\} \le 2;\\
4 & \text{otherwise.}
\end{cases}$$
\end{teo}

Theorems~\ref{prop:gamma:join} and \ref{teo.final.gamma.1.join} show that $\gamma_P$ and $\gamma_P^1$ of a join graph depend only on a few parameters of the operands: their numbers of vertices and of isolated vertices, and the values of $\gamma_P$ and $\gamma_P^1$ of their reduced graphs. This observation is the basis of the algorithm in the next section.

\section{A linear-time algorithm for PDSP and $1$-FPDSP on \texorpdfstring{$P_4$}{P4}-sparse graphs}
\label{sec:algoritmo}

In this section we show that $\gamma_P(G)$ and $\gamma_P^1(G)$ can be computed in linear time when $G$ is a $P_4$-sparse graph and, as a particular case, a cograph.
Remark~\ref{fpds.componentes.conexas} establishes that both parameters are additive over disjoint union, and the results of Section~\ref{sec:join} express both parameters for the join operation in terms of a few values of the operands.
This leads to an algorithm that works with four values stored at each node of the modular decomposition tree.
We first briefly recall the structural facts about cographs and $P_4$-sparse graphs on which the algorithm relies.

Recall from Section~\ref{sec:prelim} that cographs are the graphs that can be constructed from a collection of disjoint copies of $K_1$ by repeatedly applying disjoint union and join operations \citep{Corneil1981}.
This construction is encoded by a rooted tree, the \emph{cotree} (which is the modular decomposition tree of the cograph), whose leaves are the vertices of the graph and whose internal nodes are labeled $\cup$ or $\oplus$. Each node $x$ of the cotree represents the subgraph $G_x$ induced by the leaves of its subtree, obtained by applying the operation of $x$ to the subgraphs represented by its children. The cotree can be computed in linear time \citep{corneil1985linear}.
$P_4$-sparse graphs admit an analogous representation with one more type of node. A \emph{spider} is a graph whose vertex set is partitioned into an independent set $S=\{s_1,\dots,s_t\}$, a clique $K=\{k_1,\dots,k_t\}$, with $t\geq 2$, and a possibly empty set $R$, called the \emph{head}, whose vertices are adjacent to every vertex of $K$ and to no vertex of $S$, so that either $N(s_i)=\{k_i\}$ for every $i\in[t]$ (\emph{thin} spider) or $N(s_i)=K\setminus\{k_i\}$ for every $i\in[t]$ (\emph{thick} spider); we call $t$ the \emph{parameter} of the spider.
\citet{jamison1992recognizing} proved that a graph is $P_4$-sparse if and only if each of its induced subgraphs $H$ with at least two vertices is disconnected, has a disconnected complement, or is a spider. Consequently, the modular decomposition tree of a $P_4$-sparse graph extends the cotree with \emph{spider nodes}, whose children are the vertices of $S\cup K$ and, if $R\neq\emptyset$, one more child representing the head, which induces a $P_4$-sparse graph. This tree can be computed in linear time \citep{jamison1992linear}.

In what follows, $G=(V,E)$ is a $P_4$-sparse graph and $T$ is its modular decomposition tree, whose internal nodes represent a disjoint union ($\cup$), a join ($\oplus$) or a spider.
Since $\cup$ and $\oplus$ are associative and commutative, we may assume, at linear cost, that every $\cup$ or $\oplus$ node has exactly two children, which we denote by $a$ and $b$.
If $G$ is a cograph, $T$ is its cotree and has no spider nodes, so the algorithm applies unchanged, omitting that case.

We adopt the convention $\gamma_P^1(G)=\infty$ if the instance $(G,1)$ is infeasible, that is, if $G$ has some isolated vertex (Corollary~\ref{corolario2}), and $\infty+p=\infty$ for every $p$.

Given a node $x$ of $T$, we write
$$ n_x=|V(G_x)|,\quad i_x=|I(G_x)|,\quad
  p^0_x=\gamma_P(G_x),\quad p^1_x=\gamma_P^1(G_x),\quad
  \widehat p^0_x=\gamma_P(\widehat G_x),\quad
  \widehat p^1_x=\gamma_P^1(\widehat G_x),$$
that is, $p^k_x=\gamma_P^k(G_x)$ and $\widehat p^k_x=\gamma_P^k(\widehat G_x)$ for $k\in\{0,1\}$, where $\widehat{G}$ is the reduced graph defined in
Section~\ref{subsec:reducido}.

At each node $x$ the algorithm stores only the vector
$\bigl(n_x,\ i_x,\ \widehat p^0_x,\ \widehat p^1_x\bigr)$, while the values
$p^0_x$ and $p^1_x$ are obtained from it by the following remark.

\begin{obs}\label{obs:recuperar}
For every node $x$ of $T$,
$$p^0_x=\begin{cases}
     \widehat p^0_x+1 & \text{if } n_x\ge 2 \text{ and } i_x\ge 1,\\
     \widehat p^0_x   & \text{otherwise,}
  \end{cases}
  \qquad\qquad
  p^1_x=\begin{cases}
     \widehat p^1_x & \text{if } i_x=0,\\
     \infty         & \text{if } i_x\ge 1.
  \end{cases}$$
\end{obs}
Indeed, if $i_x=0$ then $\widehat G_x=G_x$, and if $n_x=1$ then $G_x=\widehat G_x = K_1$. If $n_x\ge 2$ and $i_x\ge 1$, $G_x$ is the disjoint union of $\widehat G_x$ and $K_1$, so that $\gamma_P(G_x)=\gamma_P(\widehat G_x)+1$ by Remark~\ref{obs.aislado}\eqref{PDS.hat.G}. Finally, if $i_x\ge1$ the instance $(G_x,1)$ is infeasible by Corollary~\ref{corolario2}.

The algorithm traverses $T$ in postorder and computes the vector of each node from the vectors of its children and the type of the node, as shown by the following results.

\begin{obs}\label{obs:hoja}
If $x$ is a leaf of $T$, then $G_x=K_1$ and its vector is $(n_x,i_x,\widehat p^0_x,\widehat p^1_x)=(1,1,1,\infty)$.
\end{obs}

\begin{lema}\label{lem:union}
Let $x$ be a $\cup$ node of $T$ with children $a,b$. Then $n_x=n_a+n_b$,
$i_x=i_a+i_b$ and
$$
  p^0_x=p^0_a+p^0_b,\qquad
  \widehat p^0_x=p^0_x-\min\{i_x,1\}, \qquad p^1_x = p^1_a + p^1_b,
$$
$$
  \widehat p^1_x=\begin{cases}
     p^1_a+p^1_b & \text{if } i_x=0,\\
     p^1_b & \text{if } i_x=1 \text{ and } n_a=1,\\
     p^1_a & \text{if } i_x=1 \text{ and } n_b=1,\\
     \widehat p^1_a+\widehat p^1_b & \text{if } i_x=1 \text{ and } n_a,n_b\ge 2,\\
     \infty & \text{if } i_x\ge 2.
  \end{cases}
$$
\end{lema}

\begin{proof}
The values $n_x$, $i_x$, $p^0_x$ and $p^1_x$ are additive over the respective values of $G_a$ and $G_b$ (Remark~\ref{fpds.componentes.conexas}), that is, $n_x=n_a+n_b$, $i_x=i_a+i_b$, $p^0_x=p^0_a+p^0_b$ and $p^1_x=p^1_a+p^1_b$.
Since $n_x\ge 2$, Remark~\ref{obs:recuperar} gives $\widehat p^0_x=p^0_x-\min\{i_x,1\}$.
Since $\widehat G_x$ is obtained from $G_x$ by removing an isolated vertex, in general $\widehat p^1_x$ cannot be deduced from $p^1_x$, and it is computed according to the value of $i_x$.

\emph{Case $i_x\ge 2$.} $\widehat G_x$ keeps an isolated vertex, so
the instance is infeasible (Corollary \ref{corolario2}) and $\widehat p^1_x=\infty$.

\emph{Case $i_x=0$.} Then $\widehat G_x=G_x$, and by additivity
$\widehat p^1_x=p^1_x=p^1_a+p^1_b$.

\emph{Case $i_x=1$.} Let $w$ be the unique isolated vertex of $G_x$.
Without loss of generality, suppose that $w \in V(G_a)$; the case $w\in V(G_b)$ is symmetric.
Then $G_b$ has no isolated vertices, so that $n_b\ge 2$ and $p^1_b=\widehat p^1_b<\infty$. If $n_a=1$, then $G_a=K_1$ and $\widehat G_x=G_b$, so $\widehat p^1_x=p^1_b$. If $n_a\ge 2$, then $\widehat G_x=\widehat G_a \cup G_b$ and, by additivity, $\widehat p^1_x=\widehat p^1_a+p^1_b=\widehat p^1_a+\widehat p^1_b$.
\end{proof}

\begin{obs}\label{obs:join}
Let $x$ be a $\oplus$ node of $T$ with children $a,b$.
Since $G_x=G_a\oplus G_b$ is connected and nontrivial, $n_x=n_a+n_b$, $i_x=0$, $\widehat G_x=G_x$, $\widehat p^0_x=p^0_x$ and $\widehat p^1_x=p^1_x$.
Moreover, the value of $p^0_x$ follows from Theorem~\ref{prop:gamma:join}, and that of $p^1_x$ is given by Corollary \ref{coro.gamma1.G.join.K1} when $G_a = K_1$ or $G_b = K_1$, and by Theorem \ref{teo.final.gamma.1.join} otherwise.
Explicitly,
$$
  p^0_x = \begin{cases}
     1 & \text{if } \widehat p^0_a=1 \text{ or } \widehat p^0_b=1,\\
     2 & \text{otherwise,}
  \end{cases}
$$
$$
  p^1_x = \begin{cases}
     \widehat p^0_b+1 & \text{if } n_a=1,\\
     \widehat p^0_a+1 & \text{if } n_b=1,\\
     2 & \text{if } n_a,n_b\ge 2 \text{ and (C2) holds},\\
     3 & \text{if } n_a,n_b\ge 2 \text{, (C2) does not hold and } \min\{\widehat p^0_a,\widehat p^0_b\}\le 2,\\
     4 & \text{otherwise,}
  \end{cases}
$$
where (C2) is the condition of Lemma~\ref{gamma1:join:equal:2}:
$$
  (n_a=2 \wedge i_a=2)\ \vee\ (n_b=2 \wedge i_b=2)\ \vee\ \widehat p^1_a=2\ \vee\ \widehat p^1_b=2\ \vee\ (\widehat p^0_a=\widehat p^0_b=1).
$$
\end{obs}

\begin{lema}\label{lem:arana}
Let $x$ be a spider node of $T$ with vertex partition $(S,K,R)$ and parameter $t \geq 2$.
Then $\bigl(n_x,\,i_x,\,\widehat p^0_x,\,\widehat p^1_x\bigr)
  =\bigl(2t+|R|,\;0,\;1,\;2\bigr)$.
\end{lema}

\begin{proof}
Let $H = G_x$ be the spider associated with $x$, with $S = \{s_1,\dots,s_t\}$ and
$K = \{k_1,\dots,k_t\}$. Since $|S| = |K| = t$, we have $n_x = 2t + |R|$.
Moreover, $K$ is a nonempty clique and every vertex of $S \cup R$ has some
neighbor in $K$; therefore $H$ is connected and, since $t \geq 2$, nontrivial.
It follows that $i_x = 0$ and that $\widehat p^k_x = p^k_x$ for $k \in \{0,1\}$.

It remains to prove that $p^0_x = \gamma_P(H) = 1$ and $p^1_x = \gamma_P^1(H) = 2$.
We show that, for every $i \in \{1,\dots,t\}$, the set $\{k_i\}$ is a
PDS of $H$, whatever the head $R$ and whether the spider is thin or
thick.

\emph{Case thin spider.} By the domination rule, $N[k_i] = K \cup R \cup \{s_i\}$ becomes monitored. Each $k_j$ with $j \neq i$ has $s_j$ as its only unmonitored neighbor and propagates to it.

\emph{Case thick spider.} By the domination rule, $N[k_i] = K \cup R \cup \{s_j : j \neq i\}$
becomes monitored, and the only unmonitored vertex is $s_i$. Since $t \geq 2$, there exists
$\ell \neq i$. Then $s_i \in N(k_\ell)$, and $k_\ell$ and every other neighbor of $k_\ell$ is already monitored,
so that $k_\ell$ propagates to $s_i$.

Since $i$ was arbitrary, $\{k_1\}$ and $\{k_2\}$ are PDSs of $H$ and, hence, $\{k_1,k_2\}$ is a $1$-FPDS of $H$.
Thus, $\gamma_P(H) = 1$ and $\gamma_P^1(H) \leq 2$, and by Proposition~\ref{pai.cota}, $\gamma_P^1(H) \geq \gamma_P(H) + 1 = 2$.
\end{proof}

Combining the previous results we obtain Algorithm~\ref{alg:p4sparse},
in which each case indicates the result that justifies it.

\begin{algorithm}
\caption{Computation of $\gamma_P(G)$ and $\gamma_P^1(G)$ for a $P_4$-sparse graph $G$}
\label{alg:p4sparse}
\begin{algorithmic}[1]
\Require Modular decomposition tree $T$ of a $P_4$-sparse graph $G$, with binarized $\cup$ and $\oplus$ nodes.
\Ensure $\gamma_P(G)$ and $\gamma_P^1(G)$ ($=\infty$ if $(G,1)$ is infeasible).
\Statex \textbf{Auxiliary values} (Remark~\ref{obs:recuperar}), for a node $y$:
\Statex \quad $p^0_y=\widehat p^0_y+1$ if $n_y\ge 2$ and $i_y\ge 1$, and $p^0_y=\widehat p^0_y$ otherwise
\Statex \quad $p^1_y=\widehat p^1_y$ if $i_y=0$, and $p^1_y=\infty$ otherwise
\For{each node $x$ of $T$ in postorder}
  \If{$x$ is a leaf} \Comment{Remark~\ref{obs:hoja}}
     \State $(n_x,i_x,\widehat p^0_x,\widehat p^1_x)\gets(1,1,1,\infty)$
  \ElsIf{$x$ is a $\cup$ node with children $a,b$} \Comment{Lemma~\ref{lem:union}}
     \State $n_x\gets n_a+n_b$; \quad $i_x\gets i_a+i_b$; \quad $\widehat p^0_x\gets p^0_a+p^0_b-\min\{i_x,1\}$
     \IfThen{$i_x=0$}{$\widehat p^1_x\gets p^1_a+p^1_b$}
     \ElsIfThen{$i_x\ge 2$}{$\widehat p^1_x\gets\infty$}
     \ElsIfThen{$n_a=1$}{$\widehat p^1_x\gets p^1_b$}
     \ElsIfThen{$n_b=1$}{$\widehat p^1_x\gets p^1_a$}
     \ElseDo{$\widehat p^1_x\gets\widehat p^1_a+\widehat p^1_b$}
  \ElsIf{$x$ is a $\oplus$ node with children $a,b$} \Comment{Remark~\ref{obs:join}}
     \State $n_x\gets n_a+n_b$; \quad $i_x\gets 0$
     \IfThen{$\widehat p^0_a=1$ \textbf{or} $\widehat p^0_b=1$}{$\widehat p^0_x\gets 1$, \algorithmicelse\ $\widehat p^0_x\gets 2$}
     \IfThen{$n_a=1$}{$\widehat p^1_x\gets\widehat p^0_b+1$}
     \ElsIfThen{$n_b=1$}{$\widehat p^1_x\gets\widehat p^0_a+1$}
     \ElsIfThen{(C2) holds}{$\widehat p^1_x\gets 2$}
     \ElsIfThen{$\min\{\widehat p^0_a,\widehat p^0_b\}\le 2$}{$\widehat p^1_x\gets 3$}
     \ElseDo{$\widehat p^1_x\gets 4$}
  \Else \Comment{spider node (does not occur if $G$ is a cograph)}
     \State $h\gets n_y$ if the head is the child $y$, and $h\gets 0$ if it is empty \Comment{$h=|R|$}
     \State $(n_x,i_x,\widehat p^0_x,\widehat p^1_x)\gets(2t+h,\ 0,\ 1,\ 2)$ \Comment{Lemma~\ref{lem:arana}}
  \EndIf
\EndFor
\State \Return $\gamma_P(G)=p^0_r$ and $\gamma_P^1(G)=p^1_r$, where $r$ is the root of $T$
\end{algorithmic}
\end{algorithm}

Before proving the correctness of the algorithm, we illustrate it with two examples:
a cograph, in which only $\cup$ and $\oplus$ nodes occur, and a
$P_4$-sparse graph that is not a cograph, in which spider nodes also appear.

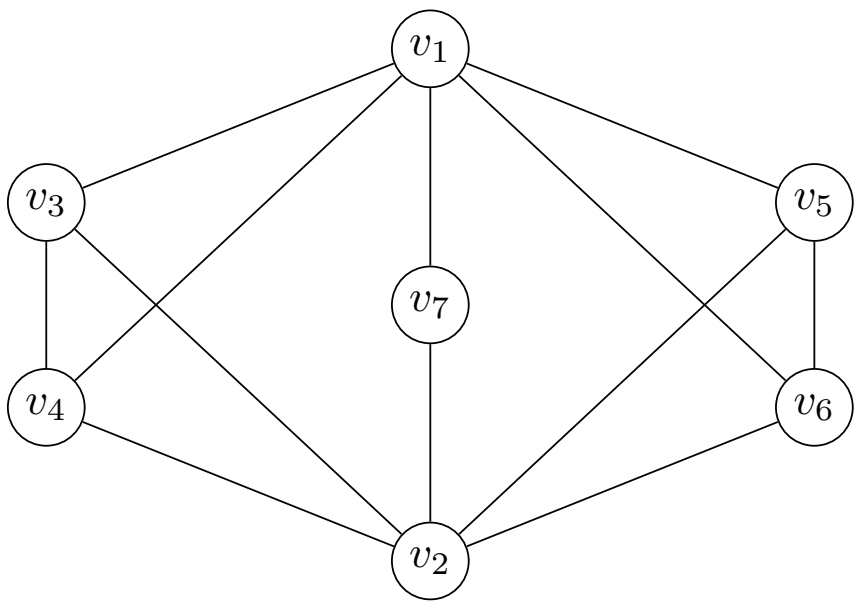
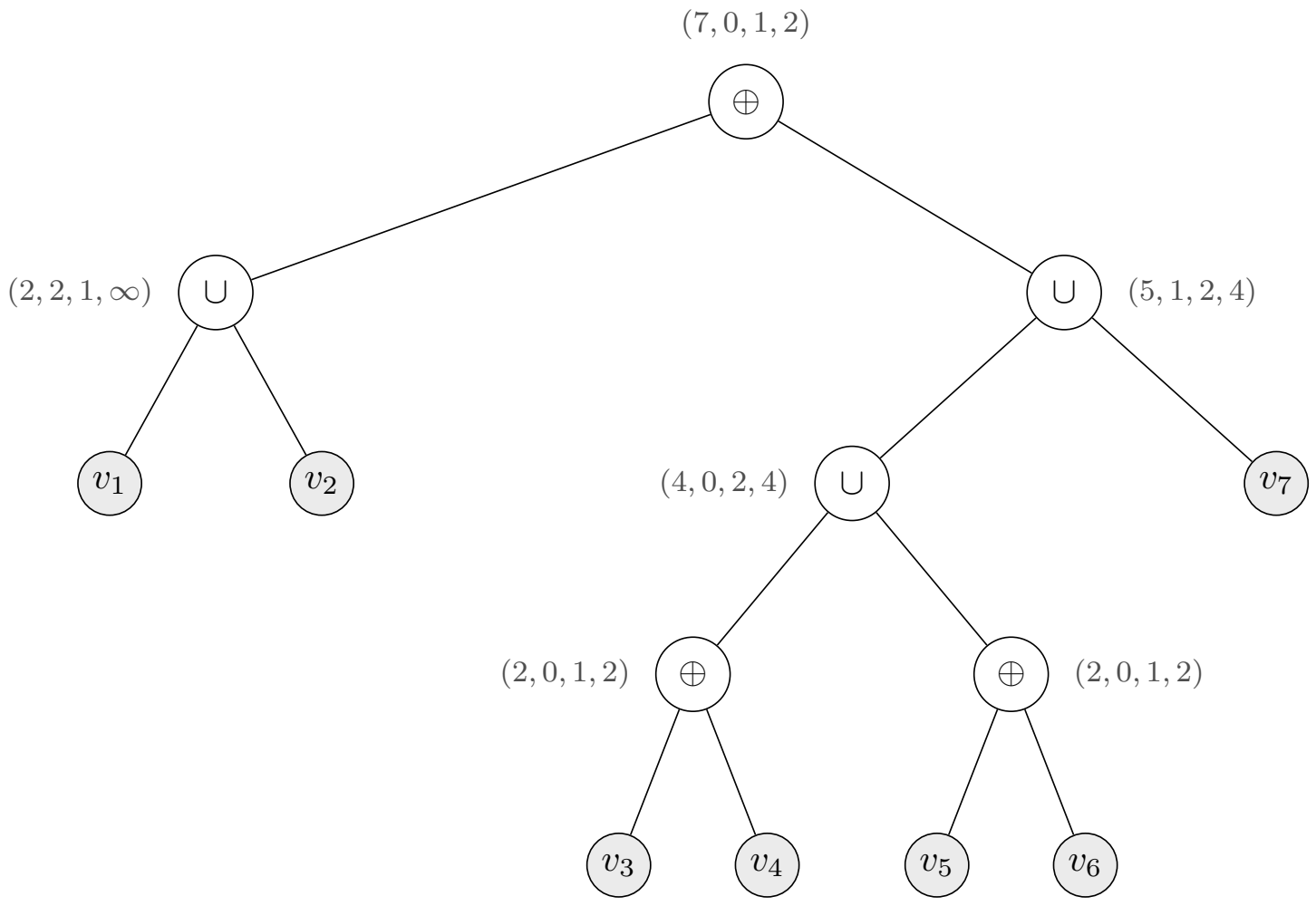
\begin{figure}
\centering
\begin{subfigure}[c]{0.35\textwidth}
\centering
\resizebox{\textwidth}{!}{%
\begin{tikzpicture}[
    v/.style={circle, draw, fill=white, minimum size=6mm, inner sep=0pt, font=\small}
  ]
  \node[v] (v1) at (0, 2)    {$v_1$};
  \node[v] (v2) at (0,-2)    {$v_2$};
  \node[v] (v7) at (0, 0)    {$v_7$};
  \node[v] (v3) at (-3, 0.8) {$v_3$};
  \node[v] (v4) at (-3,-0.8) {$v_4$};
  \node[v] (v5) at (3, 0.8)  {$v_5$};
  \node[v] (v6) at (3,-0.8)  {$v_6$};

  \foreach \x in {v3,v4,v5,v6,v7}{
    \draw (v1) -- (\x);
    \draw (v2) -- (\x);
  }
  \draw (v3) -- (v4);
  \draw (v5) -- (v6);
\end{tikzpicture}}
\caption{The graph $G$.}
\label{fig:ejemplo-grafo}
\end{subfigure}
\hfill
\begin{subfigure}[c]{0.6\textwidth}
\centering
\resizebox{\textwidth}{!}{%
\begin{tikzpicture}[
    op/.style={circle, draw, minimum size=7mm, inner sep=0pt, font=\small},
    lf/.style={circle, draw, fill=black!8, minimum size=6mm, inner sep=0pt, font=\small},
    val/.style={font=\scriptsize, text=black!70}
  ]
  \node[op] (r) at (0,0) {$\oplus$};
  \node[val, above=1mm of r] {$(7,0,1,2)$};

  \node[op] (A) at (-5,-1.8) {$\cup$};
  \node[val, left=1mm of A] {$(2,2,1,\infty)$};
  \node[lf] (l1) at (-6,-3.6) {$v_1$};
  \node[lf] (l2) at (-4,-3.6) {$v_2$};

  \node[op] (H) at (3,-1.8) {$\cup$};
  \node[val, right=1mm of H] {$(5,1,2,4)$};
  \node[lf] (l7) at (5,-3.6) {$v_7$};
  \node[op] (U) at (1,-3.6) {$\cup$};
  \node[val, left=1mm of U] {$(4,0,2,4)$};
  \node[op] (P1) at (-0.5,-5.4) {$\oplus$};
  \node[val, left=1mm of P1] {$(2,0,1,2)$};
  \node[op] (P2) at (2.5,-5.4) {$\oplus$};
  \node[val, right=1mm of P2] {$(2,0,1,2)$};
  \node[lf] (l3) at (-1.2,-7.2) {$v_3$};
  \node[lf] (l4) at (0.2,-7.2)  {$v_4$};
  \node[lf] (l5) at (1.8,-7.2)  {$v_5$};
  \node[lf] (l6) at (3.2,-7.2)  {$v_6$};

  \draw (r)--(A); \draw (r)--(H);
  \draw (A)--(l1); \draw (A)--(l2);
  \draw (H)--(U); \draw (H)--(l7);
  \draw (U)--(P1); \draw (U)--(P2);
  \draw (P1)--(l3); \draw (P1)--(l4);
  \draw (P2)--(l5); \draw (P2)--(l6);
\end{tikzpicture}}
\caption{Its binary cotree.}
\label{fig:ejemplo-cotree}
\end{subfigure}
\caption{The cograph $G=\overline{K_2}\oplus(K_2\cup K_2\cup K_1)$ and its binary
cotree, with the vector $(n_x,i_x,\widehat p^0_x,\widehat p^1_x)$ next to each
internal node $x$; leaves have vector $(1,1,1,\infty)$.}
\label{fig:ejemplo-cografo}
\end{figure}

\begin{ejem}\label{ej:cografo}
Let $G=\overline{K_2}\oplus(K_2\cup K_2\cup K_1)$ be the cograph in
Figure~\ref{fig:ejemplo-grafo}, whose binary cotree is shown in
Figure~\ref{fig:ejemplo-cotree}. By Remark~\ref{obs:join}, each
$\oplus$ node representing a $K_2$ has vector $(2,0,1,2)$. By
Lemma~\ref{lem:union}, the union of both $K_2$ has vector $(4,0,2,4)$;
adding the isolated vertex $v_7$ yields $(5,1,2,4)$, and the $\cup$ node of
the leaves $v_1$ and $v_2$ has vector $(2,2,1,\infty)$. At the root, its children
$a$ and $b$ represent $\overline{K_2}$ and $K_2\cup K_2\cup K_1$,
respectively. Since $n_a=2$ and $i_a=2$, (C2) holds, and since
$\widehat p^0_a=1$, the vector of the root is $(7,0,1,2)$. By
Remark~\ref{obs:recuperar}, $\gamma_P(G)=1$ and $\gamma_P^1(G)=2$.
\end{ejem}

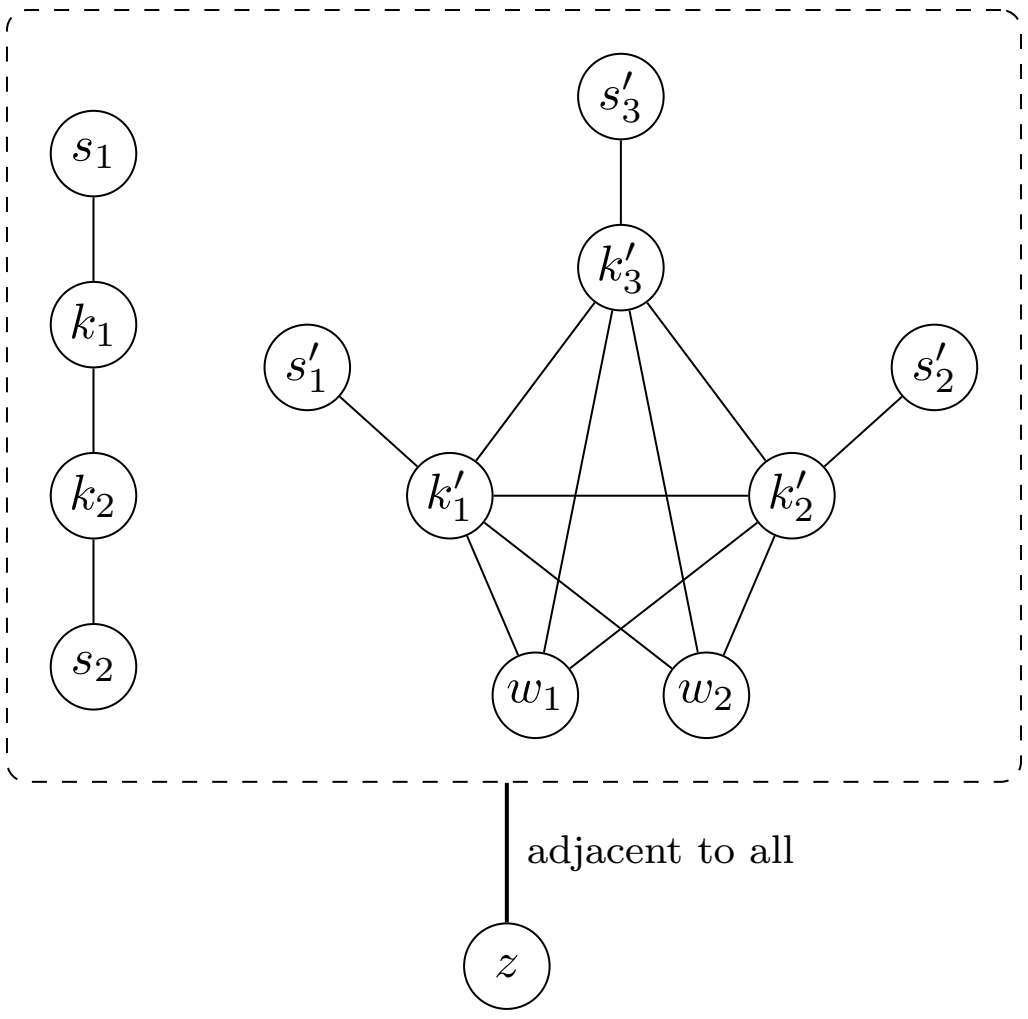
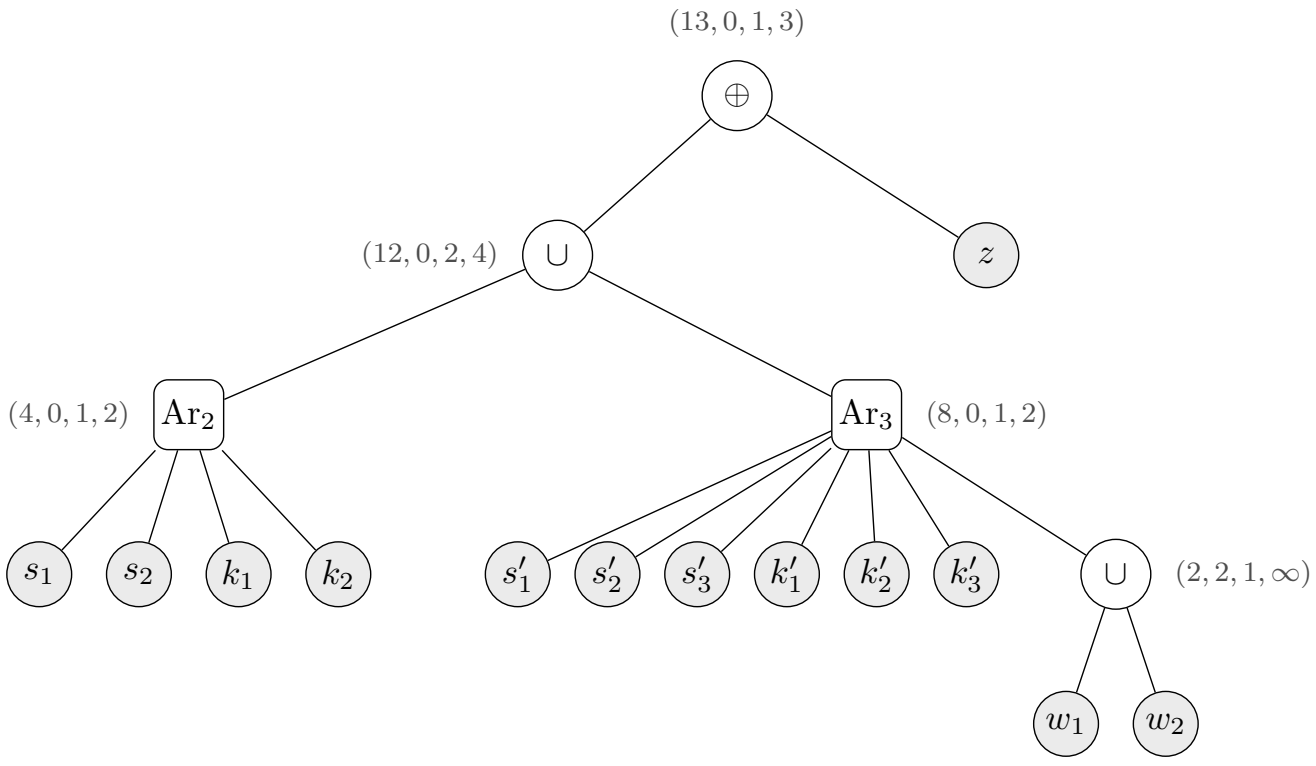
\begin{figure}
\centering
\begin{subfigure}[b]{0.42\textwidth}
\centering
\resizebox{\textwidth}{!}{%
\begin{tikzpicture}[
    v/.style={circle, draw, fill=white, minimum size=6mm, inner sep=0pt, font=\small}
  ]
  \node[v] (a1) at (0, 2.4) {$s_1$};
  \node[v] (a2) at (0, 1.2) {$k_1$};
  \node[v] (a3) at (0, 0)   {$k_2$};
  \node[v] (a4) at (0,-1.2) {$s_2$};
  \draw (a1)--(a2)--(a3)--(a4);

  \node[v] (k1) at (2.5,0)   {$k_1'$};
  \node[v] (k2) at (4.9,0)   {$k_2'$};
  \node[v] (k3) at (3.7,1.6) {$k_3'$};
  \node[v] (s1) at (1.5,0.9) {$s_1'$};
  \node[v] (s2) at (5.9,0.9) {$s_2'$};
  \node[v] (s3) at (3.7,2.8) {$s_3'$};
  \node[v] (w1) at (3.1,-1.4) {$w_1$};
  \node[v] (w2) at (4.3,-1.4) {$w_2$};
  \draw (k1)--(k2)--(k3)--(k1);
  \draw (k1)--(s1); \draw (k2)--(s2); \draw (k3)--(s3);
  \foreach \w in {w1,w2}{
    \foreach \k in {k1,k2,k3}{ \draw (\w)--(\k); }
  }

  \node[draw, rounded corners, dashed, inner sep=3mm,
        fit=(a1)(a4)(s1)(s2)(s3)(w1)(w2)] (box) {};
  \node[v] (z) at (2.9,-3.3) {$z$};
  \draw[thick] (z) -- node[right, font=\scriptsize] {adjacent to all} (box.south -| z);
\end{tikzpicture}}
\caption{The graph $G$.}
\label{fig:ejemplo-p4sparse-grafo}
\end{subfigure}
\hfill
\begin{subfigure}[b]{0.55\textwidth}
\centering
\resizebox{\textwidth}{!}{%
\begin{tikzpicture}[
    op/.style={circle, draw, minimum size=7mm, inner sep=0pt, font=\small},
    sp/.style={rectangle, draw, rounded corners, minimum height=7mm, inner sep=2pt, font=\small},
    lf/.style={circle, draw, fill=black!8, minimum size=6.5mm, inner sep=0pt, font=\small},
    val/.style={font=\scriptsize, text=black!70}
  ]
  \node[op] (r) at (0,0) {$\oplus$};
  \node[val, above=1mm of r] {$(13,0,1,3)$};

  \node[op] (U) at (-1.8,-1.6) {$\cup$};
  \node[val, left=1mm of U] {$(12,0,2,4)$};
  \node[lf] (z) at (2.5,-1.6) {$z$};

  \node[sp] (A) at (-5.5,-3.2) {$\mathrm{Ar}_2$};
  \node[val, left=1mm of A] {$(4,0,1,2)$};
  \foreach \lab/\x [count=\i] in {s_1/-7, s_2/-6, k_1/-5, k_2/-4}{
    \node[lf] (A\i) at (\x,-4.8) {$\lab$};
    \draw (A)--(A\i);
  }

  \node[sp] (B) at (1.3,-3.2) {$\mathrm{Ar}_3$};
  \node[val, right=1mm of B] {$(8,0,1,2)$};
  \foreach \lab/\x [count=\i] in {s_1'/-2.2, s_2'/-1.3, s_3'/-0.4, k_1'/0.5, k_2'/1.4, k_3'/2.3}{
    \node[lf] (B\i) at (\x,-4.8) {$\lab$};
    \draw (B)--(B\i);
  }
  \node[op] (H) at (3.8,-4.8) {$\cup$};
  \node[val, right=1mm of H] {$(2,2,1,\infty)$};
  \draw (B)--(H);
  \node[lf] (h1) at (3.3,-6.3) {$w_1$};
  \node[lf] (h2) at (4.3,-6.3) {$w_2$};
  \draw (H)--(h1); \draw (H)--(h2);

  \draw (r)--(U); \draw (r)--(z);
  \draw (U)--(A); \draw (U)--(B);
\end{tikzpicture}}
\caption{Its decomposition tree.}
\label{fig:ejemplo-p4sparse-arbol}
\end{subfigure}
\caption{The $P_4$-sparse graph $G=(A\cup B)\oplus K_1$, with $A=P_4$ and $B$ a
thin spider with $t=3$ whose head $\{w_1,w_2\}$ induces $\overline{K_2}$, and its
decomposition tree. $\mathrm{Ar}_t$ denotes a spider node with parameter
$t$; its children are the $2t$ leaves of $S\cup K$ and, if the head is nonempty, the
node representing it. Next to each internal node $x$
is $(n_x,i_x,\widehat p^0_x,\widehat p^1_x)$; leaves have vector $(1,1,1,\infty)$.}
\label{fig:ejemplo-p4sparse}
\end{figure}

\begin{ejem}\label{ej:p4sparse}
Let $G=(A\cup B)\oplus K_1$ be the graph in
Figure~\ref{fig:ejemplo-p4sparse-grafo}, where $A=P_4$ is a spider with $t=2$
and empty head, $B$ is a thin spider with $t=3$ whose head $\{w_1,w_2\}$
induces $\overline{K_2}$, and $z$ is the vertex of $K_1$. The graph $G$ is
$P_4$-sparse but not a cograph; its decomposition tree is shown in
Figure~\ref{fig:ejemplo-p4sparse-arbol}. By Lemma~\ref{lem:union}, the
$\cup$ node representing the head of $B$ has vector $(2,2,1,\infty)$.
By Lemma~\ref{lem:arana}, the spider nodes have vectors $(4,0,1,2)$ and
$(8,0,1,2)$; in particular, the vector of $B$ does not depend on whether its head
has isolated vertices. By Lemma~\ref{lem:union}, the $\cup$ node
representing $A\cup B$ has vector $(12,0,2,4)$. At the root $r$, its children $a$ and
$b$ represent $A\cup B$ and $K_1$, respectively. Since
$\widehat p^0_b=1$, we have $\widehat p^0_r=1$, and since $n_b=1$, the second row of the formula in Remark~\ref{obs:join} gives $p^1_r = \widehat p^0_a+1=3$; thus, the vector of the root is $(13,0,1,3)$. By
Remark~\ref{obs:recuperar}, $\gamma_P(G)=1$ and $\gamma_P^1(G)=3$.
\end{ejem}

Finally, we establish the correctness and the complexity of Algorithm~\ref{alg:p4sparse}.

\begin{teo}\label{teo:p4sparse}
Let $G=(V,E)$ be a $P_4$-sparse graph (in particular, a cograph).
Algorithm~\ref{alg:p4sparse} computes $\gamma_P(G)$ and $\gamma_P^1(G)$ in
$O(|V|)$ time from the modular decomposition tree $T$ of $G$, and therefore
in $O(|V|+|E|)$ time from $G$.
\end{teo}

\begin{proof}
By induction along the postorder traversal, the vector
computed by the algorithm for each node $x$ coincides with
$\bigl(n_x,\,i_x,\,\widehat p^0_x,\,\widehat p^1_x\bigr)$: the vectors of the
children have already been computed and are correct, and each case is justified by the
result indicated in its comment. Since $G_r=G$ for the root $r$,
Remark~\ref{obs:recuperar} gives $p^0_r=\gamma_P(G)$ and $p^1_r=\gamma_P^1(G)$.

The leaves of $T$ are the vertices of $G$. Binarizing the
$\cup$ and $\oplus$ nodes takes linear time and does not change the leaves; in the
resulting tree every internal node has at least two children, so it has
at most $|V|-1$ internal nodes. Since each node is processed in $O(1)$ time,
the algorithm runs in $O(|V|)$ time from $T$, and in
$O(|V|+|E|)$ time from $G$, since $T$ can be computed in linear time
\citep{jamison1992linear}.
\end{proof}

Algorithm~\ref{alg:p4sparse} computes only the values of the parameters, but optimal sets can also be obtained within the same running time, as the following remark shows.

\begin{obs}\label{obs:construir}
Algorithm~\ref{alg:p4sparse} can be extended to return an optimal PDS and an optimal $1$-FPDS of $G$ in $O(|V|)$ time, since the results invoked in it have constructive proofs. It suffices to store, in addition, an isolated vertex of $G_x$ if $i_x\geq 1$ and two arbitrary vertices of $G_x$ at each node $x$ of $T$; the sets are then recovered by a preorder traversal of $T$ that visits each node once.
\end{obs}

\section{Conclusions and future work}
\label{sec:conclusiones}
In this work we studied the fault-tolerant power dominating set problem (FPDSP). Extending the characterization of \citet{smith2022}, we showed that $k$-fault-tolerant power dominating sets ($k$-FPDSs) are exactly the sets containing at least $k+1$ vertices of every fort neighborhood of the graph, and that an instance $(G,k)$ of the FPDSP is feasible if and only if all its fort neighborhoods have at least $k+1$ vertices. From this characterization we explicitly described the feasible instances for $k\leq 3$ in connected graphs, and showed that, for fixed $k$, the problem is expressible in LinEMSOL and, therefore, polynomial on classes of graphs of bounded clique-width. In contrast, we proved that for every fixed $k$ the $k$-FPDSP is NP-complete, even on split graphs, and W[2]-hard parameterized by the solution size.

We then analyzed the join operation. We obtained bounds for $\gamma_P^k(G_1\oplus G_2)$ and, by means of the reduced graph $\widehat G$, characterized the power dominating sets of the join in terms of those of its operands. For the addition of a universal vertex, we expressed, for every $k\ge 1$ under feasibility hypotheses, $\gamma_P^k(G\oplus K_1)$ in terms of $\gamma_P^{k-1}$ of a subgraph of $G$.
We also gave expressions for $\gamma_P(G_1\oplus G_2)$ and $\gamma_P^1(G_1\oplus G_2)$ that depend on a few parameters of the operands. As an application,
we designed a linear-time algorithm that computes $\gamma_P$ and $\gamma_P^1$, together with optimal sets, on $P_4$-sparse graphs, and in particular on cographs, by keeping a vector of four values at each node of the decomposition tree.
Unlike the generic algorithm derived from the theorem of \citet{Courcelle2000}, this algorithm is simple to implement.

Some natural extensions arise from this work.
On the one hand, we characterized the feasible instances explicitly for $k\leq 3$. The same approach, based on describing the fort neighborhoods with at most $k$ vertices, can be applied to larger values of $k$, although the number of cases to consider grows with $k$.
On the other hand, it would be interesting to study the $k$-FPDSP on other graph classes and to deepen the study of its computational complexity.
Finally, we gave explicit formulas for the join of arbitrary graphs only for $k\in\{0,1\}$. We believe that the same approach, can be extended to larger values of $k$, and that it could lead to efficient algorithms for the $k$-FPDSP with $k\geq 2$ on cographs and $P_4$-sparse graphs.

\section*{Declaration of generative AI and AI-assisted technologies in the manuscript preparation process}

During the preparation of this work the authors used Claude (Anthropic) to assist with the literature search and with writing and editing the manuscript. After using this tool, the authors reviewed and edited the content as needed and take full responsibility for the content of the published article.

\bibliographystyle{plainnat}
\bibliography{references}

@article{BMBA1993,
  author = {Baldwin, T.L. and Mili, L. and Boisen, M.B. and Adapa, R.},
  journal = {IEEE Transactions on Power Systems},
  title = {Power system observability with minimal phasor measurement placement},
  year = {1993},
  volume = {8},
  number = {2},
  pages = {707--715},
  doi = {10.1109/59.260810}
}

@article{HHHH2002,
  author = {Haynes, Teresa and Hedetniemi, Sandra and Hedetniemi, Stephen and Henning, Michael},
  year = {2002},
  pages = {519--529},
  title = {Domination in Graphs Applied to Electric Power Networks},
  volume = {15},
  journal = {SIAM J. Discrete Math.},
  doi = {10.1137/S0895480100375831}
}

@article{Brueni2005,
  author = {Brueni, Dennis J. and Heath, Lenwood S.},
  title = {The {PMU} Placement Problem},
  journal = {SIAM Journal on Discrete Mathematics},
  volume = {19},
  number = {3},
  pages = {744--761},
  year = {2005},
  doi = {10.1137/S0895480103432556}
}

@article{corneil1985linear,
  author = {Corneil, D. G. and Perl, Y. and Stewart, L. K.},
  title = {A Linear Recognition Algorithm for Cographs},
  year = {1985},
  volume = {14},
  number = {4},
  doi = {10.1137/0214065},
  journal = {SIAM J. Comput.},
  pages = {926--934}
}

@inproceedings{Liao2005,
  author = {Liao, Chung-Shou and Lee, Der-Tsai},
  editor = {Wang, Lusheng},
  title = {Power Domination Problem in Graphs},
  booktitle = {Proceedings of the International Computing and Combinatorics Conference},
  series = {Lecture Notes in Computer Science},
  year = {2005},
  publisher = {Springer},
  address = {Berlin, Heidelberg},
  pages = {818--828},
  volume = {3595},
  note = {{Kunming, China}},
  doi = {10.1007/11533719_83}
}

@article{Liao2013,
  author = {Liao, Chung-Shou and Lee, D. T.},
  title = {Power Domination in Circular-Arc Graphs},
  journal = {Algorithmica},
  year = {2013},
  volume = {65},
  number = {2},
  pages = {443--466},
  doi = {10.1007/s00453-011-9599-x}
}

@article{Guo2008,
  author = {Guo, Jiong and Niedermeier, Rolf and Raible, Daniel},
  title = {Improved Algorithms and Complexity Results for Power Domination in Graphs},
  journal = {Algorithmica},
  year = {2008},
  volume = {52},
  number = {2},
  pages = {177--202},
  doi = {10.1007/s00453-007-9147-x}
}

@article{Bozeman2019,
  author = {Bozeman, Chassidy and Brimkov, Boris and Erickson, Craig and Ferrero, Daniela and Flagg, Mary and Hogben, Leslie},
  title = {Restricted power domination and zero forcing problems},
  journal = {Journal of Combinatorial Optimization},
  year = {2019},
  volume = {37},
  number = {3},
  pages = {935--956},
  doi = {10.1007/s10878-018-0330-6}
}

@article{Brimkov2019,
  author = {Brimkov, Boris and Mikesell, Derek and Smith, Logan},
  title = {Connected power domination in graphs},
  journal = {Journal of Combinatorial Optimization},
  year = {2019},
  volume = {38},
  number = {1},
  pages = {292--315},
  doi = {10.1007/s10878-019-00380-7}
}

@article{Jovanovic2020,
  author = {Jovanovic, Raka and Voss, Stefan},
  title = {The fixed set search applied to the power dominating set problem},
  journal = {Expert Systems},
  volume = {37},
  number = {6},
  pages = {e12559},
  doi = {10.1111/exsy.12559},
  year = {2020}
}

@article{Blasius2024,
  author = {Bl{\"a}sius, Thomas and G{\"o}ttlicher, Max},
  title = {An Efficient Algorithm for Power Dominating Set},
  year = {2025},
  pages = {344--376},
  volume = {87},
  journal = {Algorithmica},
  doi = {10.1007/s00453-024-01283-8}
}

@article{Buchanan2015,
  author = {Buchanan, Austin and Sung, Je Sang and Butenko, Sergiy and Pasiliao, Eduardo L.},
  title = {An Integer Programming Approach for Fault-Tolerant Connected Dominating Sets},
  journal = {INFORMS Journal on Computing},
  volume = {27},
  number = {1},
  pages = {178--188},
  year = {2015},
  doi = {10.1287/ijoc.2014.0619}
}

@article{Jean2023,
  title = {On redundant locating-dominating sets},
  journal = {Discrete Applied Mathematics},
  volume = {329},
  pages = {106--125},
  year = {2023},
  doi = {10.1016/j.dam.2023.01.023},
  author = {Devin C. Jean and Suk J. Seo}
}

@article{Slater2002,
  title = {Fault-tolerant locating-dominating sets},
  journal = {Discrete Mathematics},
  volume = {249},
  number = {1},
  pages = {179--189},
  year = {2002},
  doi = {10.1016/S0012-365X(01)00244-8},
  author = {Peter J. Slater}
}

@article{Molnar2015,
  title = {Building Damage-Resilient Dominating Sets in Complex Networks against Random and Targeted Attacks},
  journal = {Scientific Reports},
  volume = {5},
  number = {1},
  pages = {8321},
  year = {2015},
  doi = {10.1038/srep08321},
  author = {Molnár, F. and Derzsy, N. and Szymanski, B. K. and Korniss, G.}
}

@article{Pai2010,
  title = {Restricted power domination and fault-tolerant power domination on grids},
  journal = {Discrete Applied Mathematics},
  volume = {158},
  number = {10},
  pages = {1079--1089},
  year = {2010},
  doi = {10.1016/j.dam.2010.03.001},
  author = {Kung-Jui Pai and Jou-Ming Chang and Yue-Li Wang}
}

@article{Girish2024,
  author = {Girish, Lakshmi and Somasundaram, Kanagasabapathi},
  title = {Bound for the {$k$}-Fault-Tolerant Power-Domination Number},
  journal = {Symmetry},
  volume = {16},
  year = {2024},
  number = {7},
  pages = {781},
  doi = {10.3390/sym16070781}
}

@article{Aazami2010,
  author = {Aazami, Ashkan},
  title = {Domination in graphs with bounded propagation: algorithms, formulations and hardness results},
  journal = {Journal of Combinatorial Optimization},
  year = {2010},
  volume = {19},
  number = {4},
  pages = {429--456},
  doi = {10.1007/s10878-008-9176-7}
}

@article{kneis2006parameterized,
  title = {Parameterized power domination complexity},
  author = {Kneis, Joachim and M{\"o}lle, Daniel and Richter, Stefan and Rossmanith, Peter},
  journal = {Information Processing Letters},
  volume = {98},
  number = {4},
  pages = {145--149},
  year = {2006},
  doi = {10.1016/j.ipl.2006.01.007}
}

@article{smith2022,
  author = {Smith, Logan A. and Hicks, Illya V.},
  title = {New computational approaches for the power dominating set problem: Set covering and the neighborhoods of zero forcing forts},
  journal = {Networks},
  volume = {79},
  number = {2},
  pages = {202--219},
  doi = {10.1002/net.22056},
  year = {2022}
}

@article{jamison1992recognizing,
  title = {A tree representation for {$P_4$}-sparse graphs},
  journal = {Discrete Applied Mathematics},
  volume = {35},
  number = {2},
  pages = {115--129},
  year = {1992},
  doi = {10.1016/0166-218X(92)90036-A},
  author = {B. Jamison and S. Olariu}
}

@article{jamison1992linear,
  author = {B. Jamison and S. Olariu},
  title = {Recognizing {$P_4$}-sparse graphs in linear time},
  journal = {SIAM Journal on Computing},
  volume = {21},
  number = {2},
  pages = {381--406},
  year = {1992},
  doi = {10.1137/0221027}
}

@incollection{Dorbec2020,
  author = {Dorbec, Paul},
  editor = {Haynes, Teresa W. and Hedetniemi, Stephen T. and Henning, Michael A.},
  title = {Power Domination in Graphs},
  booktitle = {Topics in Domination in Graphs},
  year = {2020},
  publisher = {Springer International Publishing},
  address = {Cham},
  pages = {521--545},
  doi = {10.1007/978-3-030-51117-3_16}
}

@article{Bjorkman2023,
  title = {An introduction to {PMU}-defect-robust power domination: Bounds, bipartites, and block graphs},
  author = {Bjorkman, Beth and Conrad, Esther and Flagg, Mary},
  journal = {arXiv preprint arXiv:2312.07377},
  year = {2023}
}

@article{Xu2006,
  author = {Xu, Guangjun and Kang, Liying and Shan, Erfang and Zhao, Min},
  title = {Power domination in block graphs},
  journal = {Theoretical Computer Science},
  volume = {359},
  number = {1--3},
  pages = {299--305},
  year = {2006},
  doi = {10.1016/j.tcs.2006.04.011}
}

@article{Zhao2006,
  author = {Zhao, Min and Kang, Liying and Chang, Gerard J.},
  title = {Power domination in graphs},
  journal = {Discrete Mathematics},
  volume = {306},
  number = {15},
  pages = {1812--1816},
  year = {2006},
  doi = {10.1016/j.disc.2006.03.037}
}

@article{Dorfling2006,
  author = {Dorfling, Michael and Henning, Michael A.},
  title = {A note on power domination in grid graphs},
  journal = {Discrete Applied Mathematics},
  volume = {154},
  number = {6},
  pages = {1023--1027},
  year = {2006}
}

@article{Girish2026,
  author = {Girish, Lakshmi and Asiri, Ahmad and Somasundaram, Kanagasabapathi},
  title = {Fault-tolerance amplification in line graphs: a framework for resilient {PMU} placement in power networks},
  journal = {Scientific Reports},
  volume = {16},
  pages = {25388},
  year = {2026},
  doi = {10.1038/s41598-026-54352-z}
}

@article{Bjorkman2023robust,
  author = {Bjorkman, Beth and Conrad, Esther},
  title = {Introduction to robust power domination},
  journal = {arXiv preprint arXiv:2305.13430},
  year = {2023}
}

@article{Bjorkman2026,
  author = {Bjorkman, Beth and Brennan, Zachary and Flagg, Mary and Koch, Johnathan},
  title = {Power domination with random sensor failure},
  journal = {Australasian Journal of Combinatorics},
  volume = {94},
  number = {1},
  pages = {1--24},
  year = {2026}
}

@article{Courcelle2000,
  author = {Courcelle, Bruno and Makowsky, Johann A. and Rotics, Udi},
  title = {Linear time solvable optimization problems on graphs of bounded clique-width},
  journal = {Theory of Computing Systems},
  volume = {33},
  number = {2},
  pages = {125--150},
  year = {2000},
  doi = {10.1007/s002249910009}
}

@article{CourcelleOlariu2000,
  author = {Courcelle, Bruno and Olariu, Stephan},
  title = {Upper bounds to the clique width of graphs},
  journal = {Discrete Applied Mathematics},
  volume = {101},
  number = {1--3},
  pages = {77--114},
  year = {2000}
}

@article{Corneil1981,
  author = {Corneil, Derek G. and Lerchs, H. and Stewart Burlingham, L.},
  title = {Complement reducible graphs},
  journal = {Discrete Applied Mathematics},
  volume = {3},
  number = {3},
  pages = {163--174},
  year = {1981}
}

@book{West2001,
  author = {West, Douglas B.},
  title = {Introduction to Graph Theory},
  edition = {Second},
  publisher = {Prentice Hall},
  address = {Upper Saddle River, NJ},
  year = {2001}
}

\end{document}